\documentclass[11pt,letterpaper]{amsart}
\usepackage{amsmath,amssymb,graphicx}
\usepackage[letterpaper,textwidth=6.04in,textheight=9.02in,centering]{geometry}
\newtheorem{theorem}{Theorem}[section]
\newtheorem{proposition}[theorem]{Proposition}
\newtheorem{lemma}[theorem]{Lemma}
\newtheorem{corollary}[theorem]{Corollary}
\newcommand{\CP}{\mathbf{CP}}
\newcommand{\QQ}{\mathbf Q}
\newcommand{\FF}{\mathbf F}
\newcommand{\ZZ}{\mathbf Z}
\newcommand{\CC}{\mathbf C}
\newcommand{\PP}{\mathbf P}
\newcommand{\Heis}{\operatorname{Heis}}
\newcommand{\ii}{\mathrm i}
\begin{document}
\title {Three minimal surfaces with $p_g=0$ and  $(K^2,|\pi_1|) = (8,875),(6,1),(5,1)$}
\author{Zolt\'an Szab\'o}
\address{Department of Mathematics, Princeton University, Princeton, NJ 08544}

\email{szabo@math.princeton.edu}

\begin{abstract}
This paper constructs a new fake quadric with fundamental group $\Heis(\FF_5)\times\ZZ/7$, of order $875$.
The construction uses a simply connected Godeaux surface $G$ containing eight holomorphic $(-2)$-spheres with intersection graph
$2A_3+2A_1$. The surface $G$ is constructed and studied using a
Lefschetz pencil of genus four curves with four base points.
Two similar pencils give  simply connected surfaces of general type with $p_g=0$, one with $K^2=5$ and one with $K^2=6$.
For each of the three pencils, the paper includes pictures of the
vanishing cycles and the corresponding mapping class group identity. As a further application
all thirteen possible rank-eight ADE configurations of $(-2)$-spheres
are realized on simply connected numerical Godeaux surfaces.
\end{abstract}
\maketitle

\section{Introduction}
A fake quadric is a minimal complex surface of general type with
the same Betti numbers as $\CP^1\times\CP^1$. This is equivalent to $p_g=q=0$ and $K^2=8$. Many of the known examples are quotients of
the bidisk: surfaces isogenous to a product of curves \cite{BCG}, and quotients by irreducible lattices \cite{Dza,DR,LSV,Sha}; see
also \cite{SzFQ}.
These surfaces are aspherical, so their fundamental groups are infinite and torsion-free. More recently fake quadrics
were   constructed as covers of singular Godeaux surfaces by Carlos Rito
\cite{Rit}, and by Lev Borisov and Carlos Rito \cite{BR}. Another construction
is explored in  \cite{SzNB} using a branched cover of $\CP^1\times\CP^1$. In the latter case the fundamental group is infinite and contains an element of order two,
so the surface is not a bidisk quotient.
Borisov and Rito constructed a different kind of fake quadric, one with finite fundamental group of order  $4000$~\cite{CRNote}.
Fake quadrics are rare, and those with finite fundamental group even more so. The present paper describes one more such surface, with $|\pi_1|=875$, and a few related ones with much larger fundamental groups, of orders $91\,125=3^6\cdot5^3$ and $1\,966\,080=2^{17}\cdot3\cdot5$. All of them are eightfold covers of simply connected numerical Godeaux surfaces.

\begin{theorem}\label{main}
There is a fake quadric $X$ with
\[
 \pi_1(X)\cong \Heis(\FF_5)\times C_7.
\]
\end{theorem}

Throughout the paper we use the notation $C_n=\ZZ/n$, and  $\Heis(\FF_5)$ is the group of upper triangular $3$ by $3$
matrices over $\FF_5$ with ones on the diagonal. In particular
$|\pi_1(X)|=875$ and $H_1(X;\ZZ)=C_5\oplus C_5\oplus C_7$.

The construction follows \cite{Rit} and \cite{BR}: $X$ is a $C_4\times C_2$ cover of a singular Godeaux surface with two $A_3$
and two $A_1$ points. In their examples the minimal resolution has fundamental group $C_2$. Here the resolution $G$ is simply connected. In fact some of the other constructions discussed in the
paper also use simply-connected Godeaux surfaces, and their covers.

The main calculation is the fundamental group of the complement of the eight spheres in $G$. It has order $7000$. The calculation uses
a pencil of genus four curves with four base points and its vanishing cycles. It uses the description of the $8$-dimensional moduli
space  of the $\pi_1=1$ Godeaux surfaces by Schreyer and Stenger \cite{SS}. By imposing the condition of the $A_i$ singularities one can search for solutions in this moduli space.
A longer search turned out $11$ such surfaces  up to complex conjugation;  $G$ is one of them. By computing the vanishing cycles one then computes
the fundamental group of the complement of the singularities. For $G$ the vanishing cycles are given in the Appendix, along with some of the other examples studied in this paper. Note that this allows one to construct these manifolds also symplectically, and the corresponding $8$-fold cover then gives a genus $25$ pencil of $X$. This also gives a symplectic structure on $X$.

\subsection*{Motivation for this work}
The main motivation for this work was the study of genus four Lefschetz fibrations on the Barlow surface blown up at four points.
The Barlow surface \cite{Bar} is homeomorphic but not diffeomorphic to $\CP^2\#8\overline{\CP}{}^2$ \cite{Kot}. It belongs to an
eight-dimensional family of simply connected Godeaux surfaces
constructed by Schreyer and Stenger \cite{SS}. For a generic surface
in this family the bicanonical pencil is a Lefschetz pencil with four base points. Blowing them up gives a fibration over $\CP^1$
with four disjoint sections of square $-1$. For explicit genus four Lefschetz fibrations over a genus two surface
whose total spaces are compact complex ball quotients, see \cite{BSS}.

A natural comparison is with the elliptic fibrations on
$E(1)=\CP^2\#9\overline{\CP}{}^2$. Beauville~\cite{Bea} and Miranda
and Persson~\cite{MP} studied the extremal cases, where the fibers contain
eight $(-2)$-spheres disjoint from a section. The semistable ones are the
well-known examples $I_9I_1I_1I_1$,
$I_8I_2I_1I_1$, $I_6I_3I_2I_1$, $I_5I_5I_1I_1$, $I_4I_4I_2I_2$ and $I_3I_3I_3I_3$.
Each of them corresponds to a unique fibration and gives an identity in the mapping class group of the multiply pointed
torus. Low-dimensional topologists use such identities to build other
fibrations, usually of higher genus, and interesting, sometimes exotic,
symplectic $4$-manifolds; see for example \cite{AM,AP,Bay,BH,BK,BKS,EG,HH,KO,OS,StSz}.

The genus four fibrations behave similarly. The extremal case is to have eight $(-2)$-spheres in the fibers, forming configurations of
types $A_i$, $D_i$, $E_6$, $E_7$, $E_8$. Not every configuration
occurs. For example, $8A_1$ and $D_4+4A_1$ are ruled out by Miyaoka's bound~\cite{Miy}.
More generally, Chen and Shin~\cite{CS} recently proved that a numerical Godeaux surface has at most six disjoint $(-2)$-curves. Unlike the
elliptic case, a configuration such as $2A_3+2A_1$ can occur in several different holomorphic fibrations. Sometimes these can be told
apart by the fundamental group of the complement of the spheres. The pencil on $G$ gives the smallest $|\pi_1(X)|$ found
so far in the family of simply connected Godeaux surfaces with $2A_3+2A_1$.

The Barlow surface \cite{Bar} was the first simply connected surface of general type with $p_g=0$. Lee and Park \cite{LP} constructed
examples with $K^2=1$ and $2$, using a rational blow-down and a
$\QQ$-Gorenstein smoothing, and Park, Park and Shin \cite{PPS3,PPS4} extended the method to $K^2=3$ and $4$. For other examples see
\cite{RTU,SS,SzFQ}.

Section~\ref{sec:G5} constructs simply connected surfaces with $p_g=0$ and $K^2=5$ and $6$. They are $C_5$ and $C_6$ covers of
Godeaux surfaces with configurations $2A_4$ and $A_5+A_2+A_1$,
respectively. For both, the parameters of the pencil and pictures
of its vanishing cycles are given. We return to the fundamental group calculations
in Sections~\ref{sec:2A4} and~\ref{sec:A5A2A1}. Interestingly there are lots of other complex surfaces that can be constructed using coverings along
$8$ $(-2)$-sphere configurations and a few others also have trivial fundamental group. A few of these are briefly discussed in Section~\ref{sec:ADE}.
A more comprehensive study of these examples, their fundamental groups and vanishing cycles will appear in a separate paper.

Section~\ref{sec:ADE} realizes all thirteen ADE configurations of eight $(-2)$-spheres from the list of Hwang, Keum and Ohashi~\cite{HKO}
on simply connected Godeaux surfaces. For nine of these configurations we give examples in which the fundamental group of the
complement is cyclic of the smallest order allowed by the intersection form. For other results on ADE singularities on numerical Godeaux
surfaces, see for example~\cite{BR,CKplanes,CS,Fra,HKO,KeumQ,PSU,Rit}.

Computer calculations were central to this project. The corresponding programs were written by the AI assistants ChatGPT and Claude. For the search
part one uses a numerical argument that tracks a one complex dimensional part of the $8$-dimensional moduli space of simply-connected Godeaux surfaces.
This corresponds to just requiring a seven $-2$ sphere configuration.
When one gets close enough to the singularity that describes the maximally singular eight $-2$ spheres,
then an iteration  can get you arbitrarily close. While this is not elegant this approach is sufficient to prove existence.
In this symplectic category this part is of course much easier.
It is sufficient to write down the vanishing cycles, and these are also
presented in the appendix. For a further study of these surfaces it would be valuable to provide an arithmetic description as well that gives the exact position of
the point in the moduli space with equations. This is an ongoing project for the examples discussed in this paper.
For the reader's benefit we do include the explicit  formulas for the $G_8$ example.
It makes it easier to double-check the singularities this way. The arithmetic reconstruction
for $G_8$ was found with the help of the AI assistant Claude. 

\noindent{\bf Acknowledgments.}
I would like to thank \.Inan\c{c} Baykur, Lev Borisov, J\'anos Koll\'ar,
Peter Kronheimer, Assaf Naor, Ciprian Manolescu, Tomasz Mrowka, Peter Ozsv\'ath,
Carlos Rito, Xavier Roulleau, Andr\'as Stipsicz and Giancarlo Urz\'ua
for some interesting and very helpful discussions. This work was partially supported by the
Simons Collaboration Grant on New Structures in Low-Dimensional
Topology [SFI-MPS-LDT-00014760-14, Z.S.].

\noindent{\it Statement on the use of AI.}
The AI assistants ChatGPT and Claude provided substantial help
throughout this project, both with the computations and with the
preparation of the manuscript. The author assumes intellectual
responsibility for the mathematical statements and for any remaining
errors.

\section{The Schreyer--Stenger family}\label{family}

In this paper we will use simply connected numerical Godeaux
surfaces, in other words  simply connected minimal surfaces of general type
with $p_g=q=0$ and $K^2=1$. For these we work with the model of Schreyer and
Stenger~\cite{SS,SSspecial}, who constructed an eight-dimensional family of such surfaces. We quickly review their construction, and also fix some conventions.
The surfaces will usually be described by giving their coordinates in the eight-dimensional parameter space.

For a surface $X$ in the family, the two sections $x_0,x_1$ of $2K$ define the bicanonical pencil, with $t=x_1/x_0$, and the four sections
$y_0,\ldots,y_3$ of $3K$ map each curve of the pencil to $\PP^3$. Schreyer and Stenger describe $X$ by the relations among these
sections and four further sections $z_0,\ldots,z_3$ of $4K$.

The bicanonical pencil has four base points, and the curve over $t$ is described by the six equations:
\[
 y_iy_j+a_{ij}z_i+a_{ji}z_j+P_{ij}=0,\qquad 0\leq i<j\leq3,
\]
of~\cite[Proposition~3.11]{SS}. Here $[y_0:y_1:y_2:y_3]$ are
coordinates on
$\PP^3$, the $a_{ij}$ are linear in $t$ and parametrize a complex line in a fixed variety $\mathcal Q\subset\PP^{11}$. The polynomials $P_{ij}$ are cubic in $t$ and depend on the
line and a point $[1:u:v:w]\in\PP^3$. Eliminating the $z_i$ and the constant term gives a quadric $Q(t)$, which in general determines a cubic $C(t)$.
The fiber over $t$ is the curve $Q(t)=C(t)=0$. For parameters $a,b,c,d,e,u,v,w$ it is computed in the following way:
\begin{enumerate}
\item Put $a_{01}=1$, $a_{02}=t$, $a_{03}=1+t$, $a_{10}=1+at$,
$a_{20}=b+ct$, $a_{30}=d+et$, and find the other six $a_{ij}$, linear
in $t$, with
\[
\begin{aligned}
 a_{12}a_{13}-a_{21}a_{23}+a_{31}a_{32}&=0,&
 a_{02}a_{03}-a_{30}a_{32}+a_{20}a_{23}&=0,\\
 a_{10}a_{13}-a_{01}a_{03}+a_{30}a_{31}&=0,&
 a_{01}a_{02}-a_{10}a_{12}+a_{20}a_{21}&=0.
\end{aligned}
\]
Note that in general there are five solutions. The values $a_{12}(0)$, $a_{13}(0)$, $a_{23}(0)$ select one.
\item Put $P_{01}=vt^3$, $P_{02}=\lambda_1t^3$, $P_{03}=\lambda_2t^3$,
$P_{12}=1+\lambda_3t+\lambda_4t^2+wt^3$,
$P_{13}=\lambda_5+ut+\lambda_6t^2+\lambda_7t^3$ and
$P_{23}=\lambda_8t^3$, with $\lambda_1,\ldots,\lambda_8$ from the
linear equations of~\cite[Section~5]{SS}.
\item The quadric is
\[
Q(t)=\sum_{k=0}^7Q_kt^k=
\begin{vmatrix}
y_0y_1&y_0y_2&y_0y_3&y_1y_2&y_1y_3&y_2y_3\\
a_{01}&a_{02}&a_{03}&0&0&0\\
a_{10}&0&0&a_{12}&a_{13}&0\\
0&a_{20}&0&a_{21}&0&a_{23}\\
0&0&a_{30}&0&a_{31}&a_{32}\\
P_{01}&P_{02}&P_{03}&P_{12}&P_{13}&P_{23}
\end{vmatrix}.
\]
\item\label{sys:cubic} Solve $\sum_{k=0}^7Q_kH_{k+j}=0$, $1\leq j\leq5$, for linear
forms $H_1,\ldots,H_{12}$ in the $y_i$. When the rank is $47$ the
solution is unique up to scale, and the cubic is
\[
 C(t)=\sum_{k=0}^6t^k\sum_{j=1}^{7-k}Q_{k+j}H_j .
\]
\end{enumerate}

\section{The pencil and the eight spheres}\label{pencil}

Here, and also later we will use the convention of the previous section. The goal is to describe  the first example $G=G_8$.
Write $t=x_1/x_0$ for the coordinate used there, so that $a_{ij}(0)$ is the value of $a_{ij}$ at $(x_0,x_1)=(1,0)$.

\subsection*{The quadric for $G_8$}
The eight parameters for the first example $G=G_8$ are given
exactly on page~\pageref{par:G8}. For some of the other examples
they are found numerically, where one can show that a small neighborhood of the point in the parameter-space contains a unique surface with the prescribed singularity.
But having the coordinates explicitly is more useful and we will do that for $G_8$ below. In this case we will work 
over $\QQ(\sqrt{-19})$ and also use some change of coordinates.  For $G_8$, $t$ now
denotes the new coordinate on $\CP^1$ and $[a:b:c:d]$ the coordinates on $\CP^3$.
In these coordinates $x_1/x_0=-z(t)/h^2$, with $z$ and $h$ given
on page~\pageref{coord:G8}.
Put $\omega=(1+\sqrt{-19})/2$, with $\operatorname{Im}\omega>0$.
In the table below $(i,j)$ stands for $i+j\omega$. The quadric is
\begin{equation}\label{Q}
                       Q=fP+gR=0.
\end{equation}
Here $f,g$ are quintics in $t$, and $P,R$ are quadratic in $t$ and
in $a,b,c,d$.
\[
\begin{aligned}
 f&=4-(5-\omega)t+(6+3\omega)t^2-(4+3\omega)t^3-(8-2\omega)t^4+(6-\omega)t^5,\\
 g&=-(1-\omega)-(1+2\omega)t-(2-2\omega)t^2+(2-3\omega)t^3+\omega t^4+\omega t^5.
\end{aligned}
\]
\[
\begin{array}{c|rrr|rrr}
 &\multicolumn{3}{c|}{P}&\multicolumn{3}{c}{R}\\
 & 1&t&t^2&1&t&t^2\\ \hline
a^2 & (0,0) & (3,-2) & (1,-2) & (-2,0) & (6,0) & (5,0)\\
ab & (2,1) & (-7,1) & (-7,2) & (2,2) & (-6,-3) & (-5,-4)\\
ac & (0,3) & (-1,0) & (-7,1) & (-8,4) & (2,1) & (1,-5)\\
b^2 & (-1,-1) & (3,1) & (0,0) & (0,-2) & (-5,3) & (0,2)\\
bc & (-3,-1) & (2,0) & (1,-3) & (0,-6) & (-7,-1) & (1,3)\\
c^2 & (-6,-2) & (6,0) & (6,-4) & (8,-8) & (-2,0) & (4,2)\\
ad & (-1,0) & (-2,0) & (5,-2) & (2,0) & (-1,-4) & (5,2)\\
bd & (3,-2) & (-2,3) & (-1,-1) & (8,0) & (-7,0) & (-1,-1)\\
cd & (5,-1) & (-6,2) & (3,1) & (4,2) & (-1,-1) & (-3,1)\\
d^2 & (2,0) & (-3,0) & (1,0) & (0,2) & (2,-2) & (-1,0)
\end{array}
\]
For example, the coefficient of $a^2$ in $Q$ is
\[
 f\big((3-2\omega)t+(1-2\omega)t^2\big)
       +g\big(-2+6t+5t^2\big).
\]

\subsection*{The cubic for $G_8$}
For the quadric~\eqref{Q} the linear equations on page~\pageref{sys:cubic}
have rank $47$ over $\QQ(\omega)$. Thus the cubic $C_+(t)=C(t)$ is
determined up to scale. To write the equation near infinity, put
$u=1/t$ and define $C_-(u)$ by
\begin{equation}\label{C}
 C_+(t)-t^{-6}C_-(1/t)=Q(t)\sum_{j=1}^{12}t^{-j}\ell_j.
\end{equation}
Here the $\ell_j$ are the linear forms $H_j$ of Section~\ref{family}.
The five equations for the $\ell_j$ make the coefficients of
$t^{-1},\ldots,t^{-5}$ vanish. The surface $Y\subset\CP^1\times\CP^3$
is given in the two charts by
\[
 Q(t)=C_+(t)=0,\qquad u^7Q(1/u)=C_-(u)=0.
\]

The exponent $-6$ comes from adjunction. On the blowup at the four
base points, with exceptional curves $E_1,\ldots,E_4$, the fiber class
is $2K-\sum E_i$ and the tricanonical map
is given by $3K$. Thus $K+\sum E_i=3K-(2K-\sum E_i)$ has bidegree
$(-1,1)$. The threefold $Q=0$ has canonical class of bidegree $(5,-2)$, so $Y$ must be a divisor of bidegree $(-6,3)$ on it.

\subsection*{The four base points}
\label{coord:G8}For the vanishing cycles, use coordinates $[y_0:y_1:y_2:y_3]$
in which the base points $p,q,r,s$ are the coordinate points, in this
order. Adjoin the root $h$ with $\operatorname{Re}h>1$ of the
cubic below, and use the following coordinate $z$ on the base.
\[
 5h^3+(3-8\omega)h^2+(8\omega-18)h+5=0,\qquad
 z=h^2\,\frac{1+\omega+(\omega h-\omega+2)t}{h(1+\omega)+(2h-\omega)t}.
\]
The coordinate $z$ is defined over $\QQ(\omega,h)$.
In this coordinate three critical values lie at $0,h^2,\infty$.
To fix the order and the scaling, write $q_{ij}$ for the coefficient
of $y_iy_j$ in the quadric, put $k=-h^6(1-z/h^2)/(h-1)^2$, and take
\[
 q_{03}=-zq_{01},\qquad q_{12}=-kq_{13},\qquad zq_{23}=kq_{02}.
\]
The cubic is then given by the linear equations on page~\pageref{sys:cubic}.

\label{par:G8}In terms of the eight parameters of Section~\ref{family}, with
$x_1/x_0=-z/h^2$, the pencil has $a=1$, $c=d=0$, $b=\ii/h$, $e=b-\ii$ and
\[
\begin{aligned}
25u&=-37+197h-30h^2+\omega(-103+43h+30h^2),\\
25v&=122-307h+55h^2+\omega(193-83h-55h^2),\\
 5w&=5+27h-27h^2+\omega(-5+13h-3h^2).
\end{aligned}
\]
The line is the one on which $a_{12},a_{13},a_{23}$ take the values
$0,1,0$ at $(1,0)$. In the coordinates used for the eight parameters,
the base points $s,q,p,r$ are the coordinate points, in this order.

\subsection*{The singular fibers}
A node of order $m$ means that the map is locally projection
to $s$ on $\xi\eta=s^m$. The fiber $s=0$ then has an ordinary node. The
surface is smooth there for $m=1$ and has an $A_{m-1}$ point otherwise.

\begin{proposition}\label{nodes}
The pencil has nineteen singular fibers. Each is irreducible with one
node. There are fifteen nodes of order one, two of order four and
two of order two.
\end{proposition}

The two $A_3$ points lie over
\[
 t_{14}=-\frac{17+5\omega}{9-4\omega},\qquad
 t_{15}=\frac{1+\omega}{3}.
\]
The two $A_1$ points lie over the roots $t_{16},t_{17}$, in order
of increasing absolute value, of
\[
 (1+81\omega)t^2-(104+42\omega)t+29+50\omega=0.
\]
Write $z_i=z(t_i)$ for $14\leq i\leq17$. The circles
$u_1,u_2,u_3,u_4$ on page~\pageref{pair:G8} correspond to
$z_{15},z_{16},z_{14},z_{17}$, respectively.

\begin{proof}
For every $t\in\CP^1$, including $t=\infty$, the quadric $Q(t)$ is not
identically zero, so each fiber lies on the quadric surface $Q(t)=0$.
Write $C$ for the cubic in the chart under consideration.
In an affine chart solve $Q=C=0$, $C_{y_i}=\lambda Q_{y_i}$ for
the three affine coordinates, $\lambda$ and $z$. The quadrics at
the nineteen solutions are smooth. For the four values above, follow
the critical point of $C$ on the quadric by solving $Q=0$ and the
three derivative equations in powers of $z-z_i$. The Hessian on
the quadric is nonsingular. The first nonzero term of the critical
value has degree $4,4,2,2$, respectively. The Morse lemma with
parameters gives the stated local equations. The same calculation
gives order one at $z=0,h^2,\infty$. For the other twelve solutions
interval Newton iteration verifies the five equations. The nonsingular
Jacobian gives order one.

The Godeaux surface $G$ has Euler characteristic $11$. Blowing up
four times gives $15$. So the singular fibers, counted with
multiplicity, add up to $27$. The $A_3$
and $A_1$ chains take up $4+4+2+2=12$, and the fifteen ordinary nodes
take up the remaining $15$. Note that a $(3,3)$ curve on a smooth quadric with just one
node and no other singularity is in fact irreducible.
\end{proof}

\subsection*{The eight spheres}\label{cover}
Resolving the two $A_3$ points and the two $A_1$ points gives eight holomorphic spheres of square $-2$ in $G$.
\begin{center}
\includegraphics{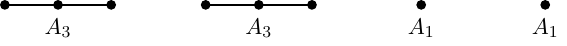}
\end{center}
From left to right the four chains lie over
$z_{14},z_{15},z_{16},z_{17}$. Let $U$ be the complement of the eight
spheres in $G$ and let $W$ be the surface obtained by contracting them.

A chain of $m-1$ spheres contracts to an $A_{m-1}$ point, locally
$\xi\eta=s^m$. This is the quotient of $\CC^2$ by the action
\[
 (u,v)\longmapsto(\zeta u,\zeta^{-1}v),\qquad
 \zeta=\exp(2\pi\ii/m).
\]
The quotient map is $(u,v)\mapsto(u^m,v^m,uv)$. The link of this singularity is the lens space $L(m,m-1)$, with fundamental group $C_m$.

\subsection*{The vanishing cycles}
For a suitable choice of paths, the vanishing cycles of $G_8$ are shown on page~\pageref{fig:G8}. Write $c_1,\ldots,c_{19}$ for these circles
in the order shown, and $T_i$ for the right-handed Dehn twist about
$c_i$. Their multiplicities are $m_1=m_2=4$, $m_3=m_4=2$, and
$m_i=1$ for $i\geq5$. The details of the calculation will appear separately.

In each picture in Appendix~\ref{app:fig}, identify sides in pairs $a$ to $A$, $b$ to $B$. This helps in following the vanishing cycles in the $22$-gon.
The word
for a circle records the successive sides through which it leaves the
polygon. Note that we are studying a Lefschetz pencil. That means that after blowup we have four sections all with self-intersection equal to $-1$. These are indicated on the picture with
yellow disks. 

\begin{corollary}\label{cor:factorization}
On the genus four fiber with small disks about the four base points
removed, we have
\[
 T_{19}\cdots T_5\,T_4^2T_3^2T_2^4T_1^4
 =T_{\partial_p}T_{\partial_q}T_{\partial_r}T_{\partial_s}.
\]
\end{corollary}

The identity can also be checked directly from the pictures.

Let $F$ now denote the closed regular fiber. For example, $c_2$ is
the red circle $\texttt{b}$ in the second picture. It gives the relation
$b^4=1$ in $\pi_1(U)$. Putting back the corresponding three spheres
gives $b=1$.

The following is straightforward and uses the van Kampen theorem.

\begin{lemma}\label{lem:pi1}
We have
\[
 \Gamma=\pi_1(U)=
 \pi_1(F)/\langle\!\langle c_i^{m_i},\ 1\le i\le19
                         \rangle\!\rangle .
\]
For $m_i>1$, $c_i$ represents a generator of the corresponding
link group, up to conjugacy and orientation.
\end{lemma}

A calculation using the vanishing cycles then gives

\begin{proposition}\label{data}
Let $\Gamma=\pi_1(U)$ and $D=C_4\oplus C_2$. Then
\[
 \Gamma_{\rm ab}=D,\qquad
 [\Gamma,\Gamma]\cong\Heis(\FF_5)\times C_7.
\]
With suitable choices of generators, the images in $D$ of the four
link groups are generated, from left to right, by
\[
              (1,0),\quad(3,1),\quad(0,1),\quad(2,1).
\]
\end{proposition}

\subsection*{The eightfold cover}
The abelianization $\Gamma\to H_1(U)=D$ gives an eightfold cover of $U$. Since the four elements above have orders $4,4,2,2$, filling in
$2+2+4+4=12$ four-balls gives $X$, with $\pi_1(X)=[\Gamma,\Gamma]$.
The pencil lifts to a genus $25$ pencil on $X$ with $32$ base points, whose vanishing cycles are the lifts of the $c_i$.

Holomorphically, $X$ is the normalization of $W$ in the cover of its
smooth part~\cite[Theorem~3.4]{Mil}.
It follows that $X$ is smooth and $K_X$ is the pullback of $K_W$.
Computing the Euler characteristic is straightforward. At the start we have $e(G)=11$. The sphere configuration has $e=12$,
so $e(U)=-1$. The eight-fold cover has $e=-8$, and filling in the twelve four-balls gives $e(X)=4$.
Since $\pi_1(X)$ is finite we have  $b_1(X)=0$ and $b_2(X)=2$.
Simple topological arguments (for example the existence of an almost complex structure) imply
that $b_2^+(X)$ is odd so $b_2^+(X)=b_2^-(X)=1$.

We still need to show that $X$ is of general type. This can be seen in lots of ways. For example the finite non-trivial fundamental group rules out
the other possibilities. Similarly minimality also can be seen for example from the fact
that a possible blow-down would create a fake $\CP^2$, while fake $\CP^2$-s have infinite fundamental groups. This proves Theorem~\ref{main}.

\section{Simply connected surfaces with $K^2=5$ and $6$}\label{sec:G5}\label{sec:G6}
The goal of this section is to find Godeaux surfaces $G_5$ and $G_6$
in the family of Section~\ref{family}, with configurations $2A_4$ and
$A_5+A_2+A_1$, respectively. The coordinate on the base is $t=x_1/x_0$.

Near a node the pencil on the canonical model has equation
$\xi\eta=\varphi(t)$, where $\varphi$ depends on the eight parameters. For a node of order $m$ we require
\[
 \varphi(t_0)=\varphi'(t_0)=\cdots=\varphi^{(m-1)}(t_0)=0,\qquad \varphi^{(m)}(t_0)\ne0.
\]
Since $t_0$ is also an unknown, we expect $m-1$ conditions. Resolving the resulting $A_{m-1}$ point gives a chain of $m-1$ spheres of square
$-2$. For $G_5$ we want two nodes of order five and for $G_6$ three nodes of orders $6,3,2$. In both cases we expect isolated solutions.

To find $G_5$ we started with a pencil with nodes of orders $6,3,2$. Lowering the order of the first node to five leaves seven conditions.
We followed this family numerically until the other two nodes came together to form a second node of order five.

The parameters were found numerically and are listed on
page~\pageref{par:three}. Newton iteration and
interval arithmetic prove the existence of nearby exact solutions
with the prescribed orders of vanishing. There is also a topological argument discussed in the next section.

Note that already the nearby pencils allow us to compute the vanishing cycles. Under a small generic perturbation a node of order $m$ gives rise to $m$
ordinary critical values with isotopic vanishing cycles. Thus we can recover the vanishing cycle of the original node from the perturbed pencil.

Each pencil has nineteen singular fibers, some of them correspond to the sphere configurations and the others are all irreducible with one node each.
This gives seventeen nodes of order one for $G_5$ and sixteen for $G_6$. The vanishing cycles are drawn on pages~\pageref{fig:G5} and~\pageref{fig:G6}.

By Lemma~\ref{lem:pi1} the vanishing cycles give
$\pi_1(U_5)\cong C_5$, where $U_5$ is the complement
of the eight spheres in $G_5$. The universal cover of $U_5$ extends to a smooth simply connected five-fold cover $X_5$ of the
canonical model $W_5$, with $e(X_5)=7$.

The pencil lifts to $X_5$. Its fiber is the five-fold cover of the
regular fiber $F$ given by $\pi_1(F)\to\pi_1(U_5)$, of genus $16$,
and there are $20$ base points. An ordinary vanishing cycle lifts to
five circles, and the two of order five lift to one circle each. This gives $17\cdot5+2=87$ positive twists, whose product is the
product of the $20$ boundary twists.

The class $K_{X_5}$ is the pullback of $K_{W_5}$, and the pencil on
$W_5$ is bicanonical. So the fibers of the pencil on $X_5$ represent
$2K_{X_5}$, and $K_{X_5}\cdot C\ge0$ for every curve $C$. It follows that  $X_5$
is minimal, and since $K_{X_5}^2=5>0$ it is of general type, with $p_g=q=0$.

The same argument also works for $G_6$. Now $\pi_1(U_6)\cong C_6$, which
gives a simply connected six-fold cover $X_6$ of $W_6$ with
$e(X_6)=6$. Its pencil has genus $19$ and $24$ base points, with
$16\cdot6+1+2+3=102$ positive twists, and $X_6$ is minimal and of
general type, with $K_{X_6}^2=6$ and $p_g=q=0$.

\section{The eighth sphere}\label{sec:eighth}
There are several ways to show that a pencil with eight spheres
exists. For $G_8$ the solution is written down exactly in
Section~\ref{pencil}. For $G_5$ and $G_6$, Newton iteration and
interval arithmetic give an exact solution near the numerical one; this
is a computer version of the implicit function theorem. There is also a topological interpretation.

An example with eight spheres can be found by keeping seven spheres and following the resulting curve $S$ in parameter space until an
eighth sphere appears at a point $s_0\in S$. This is how $G_5$ was found
in Section~\ref{sec:G5}, and how the examples of
Section~\ref{sec:ADE} are found. Near $s_0$ two critical values of the
pencil come together. Take a small circle in $S$ around $s_0$. If the
two critical values wind around each other once along the circle, they
must meet inside the disk. If their vanishing cycles are
isotopic, the two nodes merge into a node of higher order and the
corresponding chain gains a sphere.
If the cycles meet once, the collision produces a cusp. All of this can be computed on the circle,
where the pencil is as generic as the seven spheres allow.

\section{ADE singularities}\label{sec:ADE}

For each of thirteen configurations $R$ of eight holomorphic $(-2)$-spheres,
let $G(R)$ be a simply connected Godeaux surface realizing $R$. Write
$D(R)$ for their union and $U(R)=G(R)\setminus D(R)$. A superscript
$(i)$ distinguishes examples of the same type.
For the surfaces of Sections~\ref{pencil} and~\ref{sec:G5} we write
\[
 G_5=G(2A_4),\qquad G_6=G(A_5+A_2+A_1),\qquad
 G_8=G^{(1)}(2A_3+2A_1).
\]

For an overview of ADE singularities on Godeaux surfaces, see~\cite{HKO}.

The main idea is to keep seven spheres and follow the resulting one-parameter family until an eighth appears.
One can for example start with a pencil of type $A_5+A_2+A_1$ over
$\QQ(\theta)$, where $\theta^3-\theta-1=0$. Deleting the middle sphere
of the $A_5$ chain leaves $3A_2+A_1$. This family has limits of types
$4A_2$ and $E_6+A_2$. Splitting the node of order six as $4+2$ leaves $A_3+A_2+2A_1$ and leads to $E_7+A_1$.

The following picture shows one possible way to travel between different sphere configurations. In practice one could travel in different
ways and find over the same ADE label different sphere configurations. For example the $\pi_1$ of the complement of the sphere configurations could be different.

\begin{center}
\includegraphics{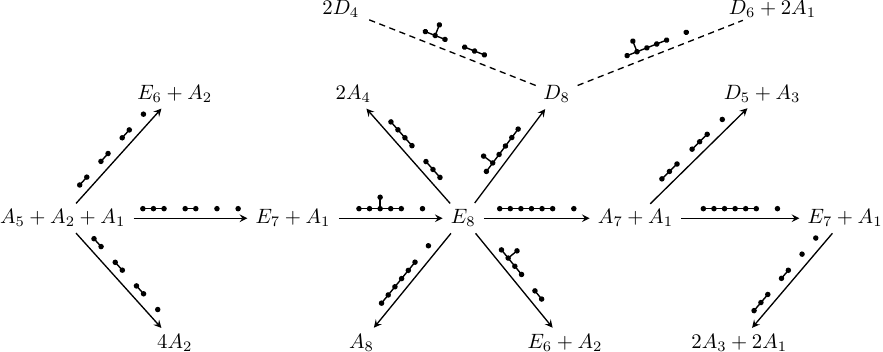}
\end{center}

Repeated labels stand for different pencils. The lower right vertex is
$G_8$ of Section~\ref{pencil}. The pencils of types $2A_4$ and
$A_5+A_2+A_1$ differ from $G_5$ and $G_6$ of Section~\ref{sec:G5},
respectively.

By adjunction the lattice $L(R)$ spanned by the spheres lies in
$K^\perp$, where $K$ is the canonical class. Since $K^2=1$, $K^\perp$ is
unimodular of rank eight. The exact sequence of $(G(R),U(R))$ identifies
$H_1(U(R);\ZZ)$ with the cokernel of the intersection map
$K^\perp\to L(R)^*$. Thus
\[
 |H_1(U(R);\ZZ)|=[K^\perp:L(R)]=\sqrt{|\det L(R)|}.
\]
This gives a lower bound for the order of $\pi_1(U(R))$. In the first nine
cases the vanishing cycles give a cyclic group of this order. The other
four cases are discussed separately. The coefficients of the pencils
are given in Appendix~\ref{app:coeff}.

\subsection{The $E_8$ configuration}\label{sec:E8}
The fiber over $t_*$ has an ordinary cusp with local monodromy
$(T_yT_x)^5$. The seventeen ordinary vanishing cycles form eight
pairs $(u_j,v_j)$ and a single circle $w$ (page~\pageref{fig:E8}).

The circles $u_1,u_2,v_3,v_4,u_5,v_6,u_7,u_8$
normally generate $\pi_1(F)$. Thus $\pi_1(U(E_8))=1$.
It follows that $U(E_8)\simeq S^2$. Contracting the eight spheres
gives a surface homotopy equivalent to $\CP^2$.

\subsection{The $D_8$ configuration}\label{sec:D8}
The ordinary cusp over $t_*$ has monodromy $T_y^4(T_yT_x)^3$.
The seventeen ordinary vanishing cycles again form eight pairs and
a single circle $w$ (page~\pageref{fig:D8}). Eight of them give
\[
 \pi_1(F)/\langle\!\langle u_4,v_4,u_5,u_6,u_7,u_8,v_8,w\rangle\!\rangle
 \cong \langle\texttt{b}\mid\texttt{b}^2=1\rangle
 \cong \pi_1(U(D_8))\cong C_2.
\]
The circle $x$ represents the identity and $y$ the nontrivial element.

\subsection{The $A_8$ configuration}\label{sec:A8}
The node of order nine over $t_*$ has local equation $\xi\eta=(t-t_*)^9$
and monodromy $T_{u_1}^9$. The ordinary circles on page~\pageref{fig:A8} are
$v_1$, the pairs $(u_j,v_j)$ for $2\le j\le9$ and $w$.

Eight of the eighteen ordinary vanishing cycles give
\[
 \pi_1(F)/\langle\!\langle v_1,v_2,u_4,v_4,u_5,v_5,u_6,v_6\rangle\!\rangle
 \cong \langle\texttt{a}\mid\texttt{a}^3=1\rangle
 \cong \pi_1(U(A_8))\cong C_3.
\]
The circle $u_1$ represents a generator.
Note that a triple cover gives a $K^2=3$ minimal complex surface of general type
with $p_g=0$.

\subsection{The $E_7+A_1$ configuration}\label{sec:E7A1}
The fiber over $t_{E_7}$ has an ordinary cusp and the fiber over $t_{A_1}$
has a node of order two. Their local monodromies are
$(T_xT_yT_x)^3$ and $T_z^2$, respectively.

Eight of the sixteen ordinary vanishing cycles on page~\pageref{fig:E7A1} give
\[
 \pi_1(F)/\langle\!\langle u_1,v_3,u_4,v_4,u_5,v_5,v_6,u_8\rangle\!\rangle
 \cong \langle\texttt{k}\mid\texttt{k}^2=1\rangle
 \cong \pi_1(U(E_7+A_1))\cong C_2.
\]
Each of $x,y,z$ represents the nontrivial element.

\subsection{The $A_7+A_1$ configuration}\label{sec:A7A1}
The fibers over $t_{A_7}$ and $t_{A_1}$ have nodes of orders eight
and two, with monodromies $T_{u_1}^8$ and $T_{u_2}^2$.

Eight of the seventeen ordinary vanishing cycles on page~\pageref{fig:A7A1} give
\[
 \pi_1(F)/\langle\!\langle v_1,v_2,u_3,v_3,v_5,u_6,u_9,w\rangle\!\rangle
 \cong \langle\texttt{h}\mid\texttt{h}^4=1\rangle
 \cong \pi_1(U(A_7+A_1))\cong C_4.
\]
The circle $u_1$ represents a generator and $u_2$ its square.

The fourfold cover has one $A_1$ point over $A_7$ and two smooth
points over $A_1$. Its minimal resolution $X$ is simply connected
with $K_X^2=4$ and $p_g(X)=0$.

\subsection{The $E_6+A_2$ configuration}\label{sec:E6A2}
This example $G(E_6+A_2)$ lies on a $3A_2+A_1$ family. Two $A_2$ points
and the $A_1$ point came together to form the $E_6$ point.
Deleting the trivalent vertex of $E_6$ recovers $3A_2+A_1$.

The fiber over $t_{E_6}$ has an ordinary cusp and the fiber over
$t_{A_2}$ has a node of order three. Their local monodromies are
$(T_yT_x)^4$ and $T_z^3$, respectively.

Eight of the sixteen ordinary vanishing cycles on page~\pageref{fig:E6A2} give
\[
 \pi_1(F)/\langle\!\langle u_2,v_2,u_3,v_4,u_7,v_7,u_8,v_8\rangle\!\rangle
 \cong \langle\texttt{a}\mid\texttt{a}^3=1\rangle
 \cong \pi_1(U(E_6+A_2))\cong C_3.
\]
With the orientations in the drawing, $z$ represents a generator
and both $x$ and $y$ represent its inverse.

The triple cover is smooth over $A_2$. Over $E_6$ one  gets a $D_4$ point,
since the kernel of the map from the binary tetrahedral group to $C_3$
is the quaternion group $Q_8$~\cite{Rei}. The resolution is simply
connected with $p_g=0$ and $K^2=3$.

\subsection{The $2A_4$ configuration}\label{sec:2A4}
For the pencil $G_5=G(2A_4)$ of Section~\ref{sec:G5} we use
the numbering on page~\pageref{fig:G5}.

The two nodes of order five have local monodromies $T_1^5$ and $T_2^5$.
Eight of the seventeen
ordinary vanishing cycles give
\[
 \pi_1(F)/\langle\!\langle c_9,\ldots,c_{16}\rangle\!\rangle
 \cong \pi_1(U_5)\cong C_5.
\]
The circle $c_1$ represents a generator and $c_2$ its square.
The search found three more conjugate pairs with the same complement group.
Their $C_5$-covers are also simply connected surfaces of general type with $K^2=5$ and $p_g=0$.

\subsection{The $A_5+A_2+A_1$ configuration}\label{sec:A5A2A1}
Consider $G_6=G(A_5+A_2+A_1)$ from Section~\ref{sec:G6}.
The three nodes of orders six, three and two have local monodromies
$T_1^6$, $T_2^3$ and $T_3^2$ (page~\pageref{fig:G6}).

The vanishing cycles give $\pi_1(U_6)\cong C_6$.

The intermediate triple cover $X_6/C_2$ has four nodes. Its resolution
is simply connected with $p_g=0$, $K^2=3$ and a genus ten Lefschetz pencil.

\subsection{The $D_5+A_3$ configuration}\label{sec:D5A3}
Starting with $G(A_7+A_1)$, one can split the node of order eight into two
nodes of order four and follow the $2A_3+A_1$ family numerically.
One of these nodes came together with the node of order two and an
ordinary node. In the drawing on page~\pageref{fig:D5A3} the two local
monodromies are $T_y(T_yT_x)^3$ and $T_z^4$. The vanishing cycles give
$\pi_1(U(D_5+A_3))\cong C_4$, generated by $z$, with $x=z^{-1}$ and $y=z^2$.

The fourfold cover is smooth over $A_3$. Over $D_5$ one  gets an $A_2$
point, since the commutator subgroup of the binary dihedral group of
order twelve is $C_3$. The resolution is simply connected with $p_g=0$
and $K^2=4$. 

\subsection{The $4A_2$ configuration}\label{sec:4A2}
The intersection form gives $H_1(U(4A_2);\ZZ)\cong C_3\oplus C_3$.
The ninefold abelian cover of the complement completes to a smooth
surface $Y$ with $K_Y^2=9$ and $e(Y)=3$. If the complement group
were abelian, $Y$ would be a simply connected fake projective plane,
which is impossible.

Keum~\cite[Corollary~3.2]{KeumQ} found $4A_2$ on $C_3^2$-quotients of fake projective planes. Up to complex conjugation,
exactly two such quotients have simply connected resolutions~\cite[Table~1]{CKplanes}.
Both complement groups are infinite. Let's label the covering planes
$Y^{(i)}$ of $G^{(i)}(4A_2)$ so that
$H_1(Y^{(1)};\ZZ)=C_2\oplus C_{26}$ and $H_1(Y^{(2)};\ZZ)=C_7$.
Up to complex conjugation their Cartwright--Steger labels are
$Y^{(1)}=(\mathrm{C18},p=3,\varnothing,d_3D_3)$ and
$Y^{(2)}=(\mathrm{C2},p=2,\{3\},d_3D_3)$~\cite[Table~1]{CKplanes}.

\subsection{The $2A_3+2A_1$ configuration}\label{sec:2A32A1}
For $R=2A_3+2A_1$, Frapporti~\cite{Fra} and Rito~\cite{BR,Rit} found
Godeaux surfaces with fundamental groups $C_4$ and $C_2$, respectively.
The two nodes of order four and two of order two leave fifteen ordinary nodes.
Of our eleven simply connected examples up to complex conjugation, five have finite
complement group. We denote them by $G^{(i)}(R)$, with $G^{(1)}(R)=G_8$
of Section~\ref{pencil}. For $i=1,\ldots,5$ the groups $\pi_1(U^{(i)}(R))$
have orders $7\,000$, $729\,000$, $729\,000$, $15\,728\,640$ and
$15\,728\,640$, respectively.
Dividing by eight gives the three orders $875$, $91\,125$ and
$1\,966\,080$ for the fundamental groups of the covers.
The three deck involutions of the eightfold cover give quotients with
four nodes. Their resolutions have $p_g=0$, $K^2=4$ and genus thirteen
Lefschetz pencils. For $i=1,\ldots,5$ the numbers of simply connected
resolutions are $0,2,2,1,1$, respectively. The six examples with
infinite complement group give five further simply connected resolutions.

The drawings appear on pages~\pageref{pair:G8}--\pageref{fig:Q1}.
The coefficients are on page~\pageref{par:G8} for $i=1$ and on
page~\pageref{par:finite} for $2\le i\le5$.

\subsection{The $2D_4$ configuration}\label{sec:2D4}
Take $(a,b,c,d,e)=(1,\ii,0,0,-\ii)$, $(u,v,w)=(3,-3,2)$ and the line
on which $a_{12},a_{13},a_{23}$ take the values $0,1,0$ at $(1,0)$.
The base points $s,q,p,r$ are the coordinate points, in this order.
This pencil over $\QQ$ has fifteen ordinary nodes and two cusps over
the roots of $t^2+t+1=0$. The local monodromies at $(-1+\sqrt3\,\ii)/2$
and $(-1-\sqrt3\,\ii)/2$ are $(T_{y_1}T_{x_1})^3$ and
$(T_{y_2}T_{x_2})^3$, respectively.
From the vanishing cycles on page~\pageref{fig:2D4} one gets
\[
 \pi_1(U(2D_4))\cong D_{14}\times C_2,\qquad
 |\pi_1(U(2D_4))|=28,
\]
where $D_{14}$ is the dihedral group of order fourteen.

\subsection{The $D_6+2A_1$ configuration}\label{sec:D62A1}
Take $a=1$, $c=d=0$, the line on which $a_{12},a_{13},a_{23}$ take the
values $0,1,0$ at $(1,0)$, and
\[
 b\simeq1.529884\,\ii,\quad e\simeq-0.992470,\quad
 u\simeq1.569877,\quad v\simeq0.405656,\quad w\simeq0.372802.
\]
The base points $s,q,p,r$ are the coordinate points, in this order.
This pencil has fifteen ordinary nodes, two nodes of order two over
$t\simeq-0.030093$ and $t\simeq-0.285349$, with local monodromies
$T_{u_1}^2$ and $T_{u_2}^2$, and a cusp over $t\simeq-0.994564$ with
local monodromy $T_y^2(T_yT_x)^3$.
The vanishing cycles on page~\pageref{fig:D62A1} give
\[
 \pi_1(U(D_6+2A_1))\cong D_{14}\times C_2,\qquad
 |\pi_1(U(D_6+2A_1))|=28.
\]

\clearpage
\appendix
\section{Vanishing cycles}\label{app:fig}\label{cycles}
Hurwitz moves and a change of cuts give the paired drawings of
$G_8$, $G_5$ and $G_6$ on pages~\pageref{pair:G8}, \pageref{pair:G5}
and~\pageref{pair:G6}, respectively.

\begin{center}
\includegraphics[width=.92\textwidth]{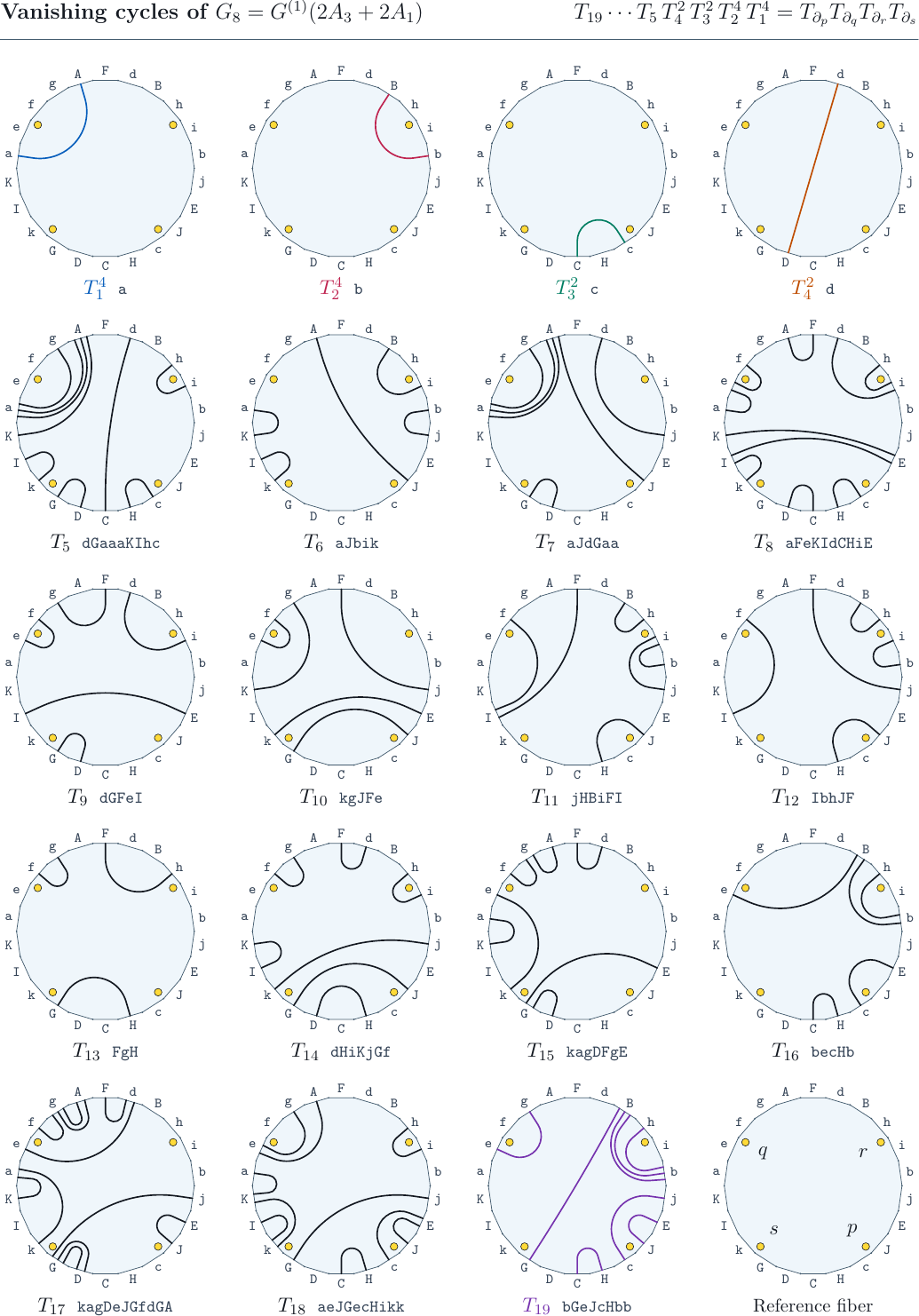}\label{fig:G8}
\end{center}
\clearpage

\begin{center}
\includegraphics[width=\textwidth]{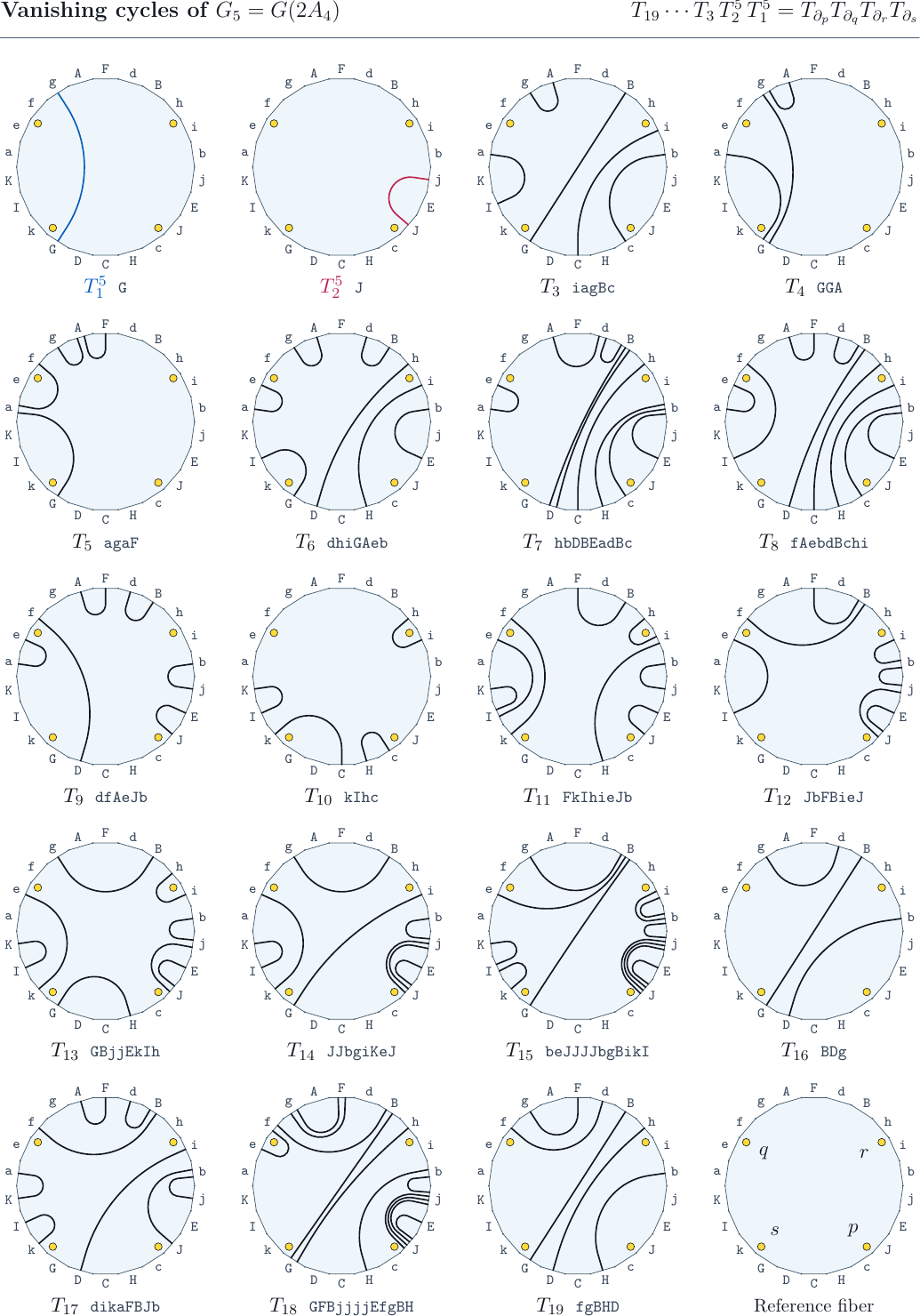}\label{fig:G5}
\end{center}
\clearpage

\begin{center}
\includegraphics[width=\textwidth]{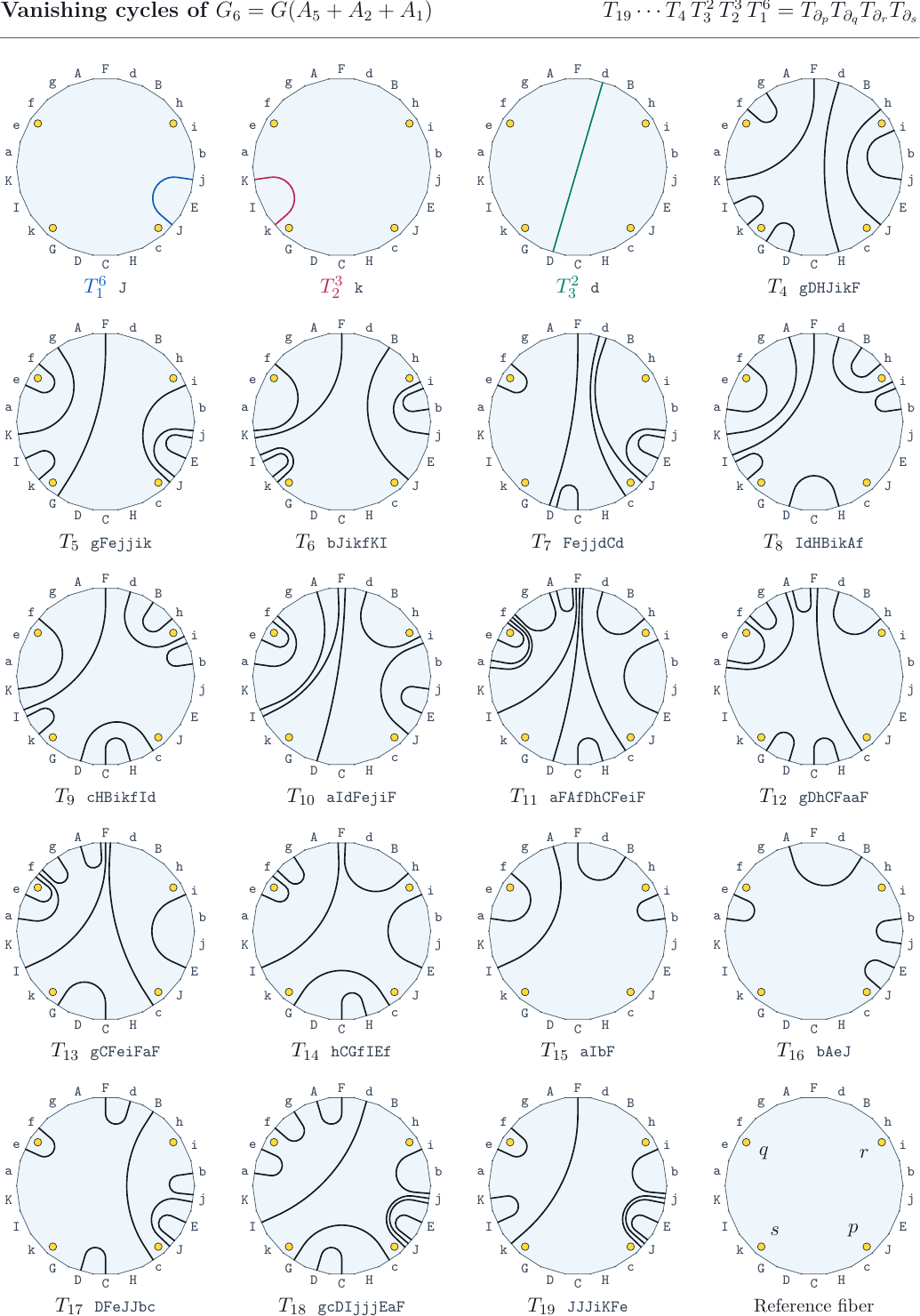}\label{fig:G6}
\end{center}
\clearpage

\begin{center}
\includegraphics[height=.963\textheight]{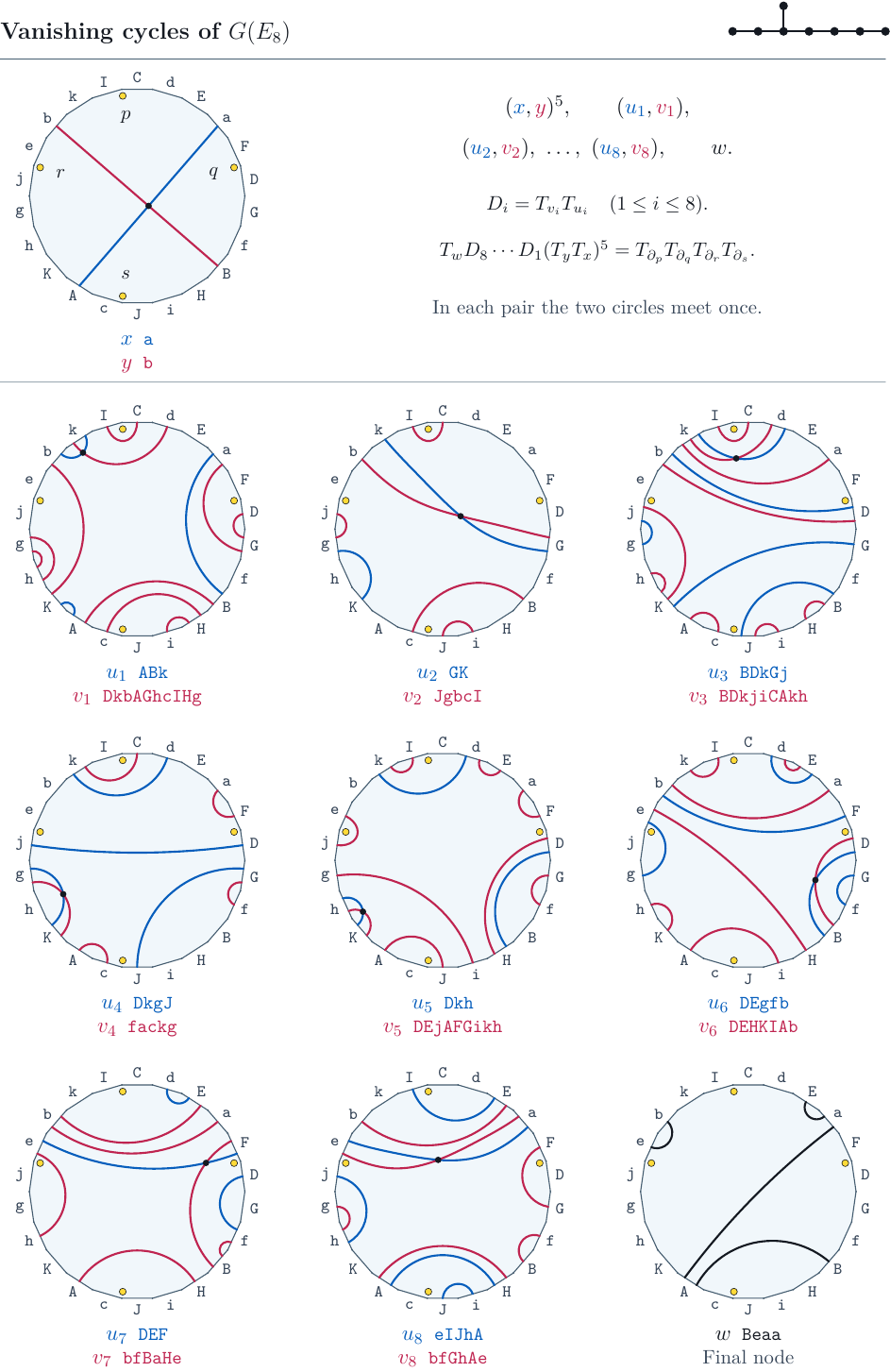}\label{fig:E8}
\end{center}
\clearpage

\begin{center}
\includegraphics[height=.963\textheight]{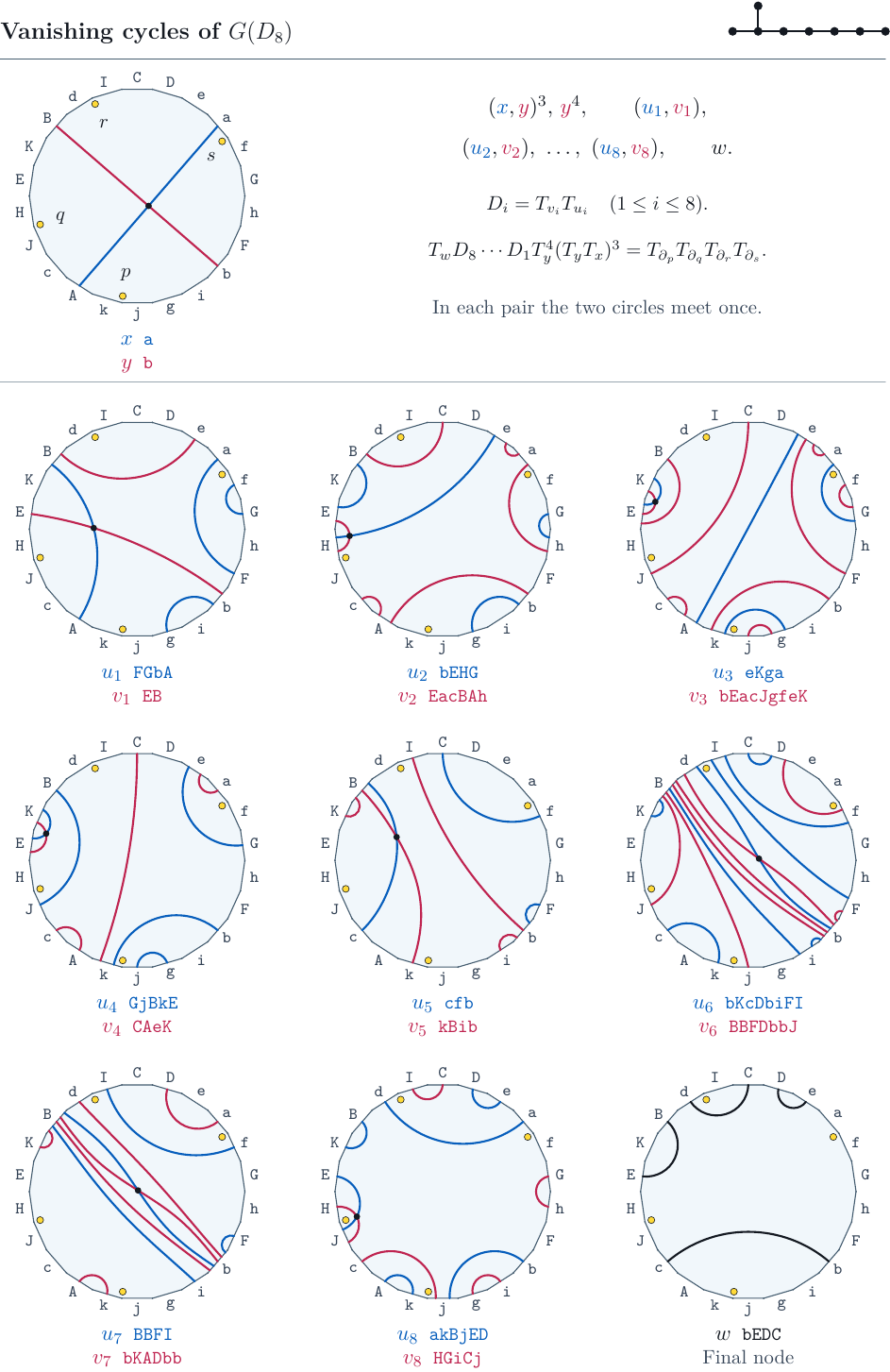}\label{fig:D8}
\end{center}
\clearpage

\begin{center}
\includegraphics[height=.963\textheight]{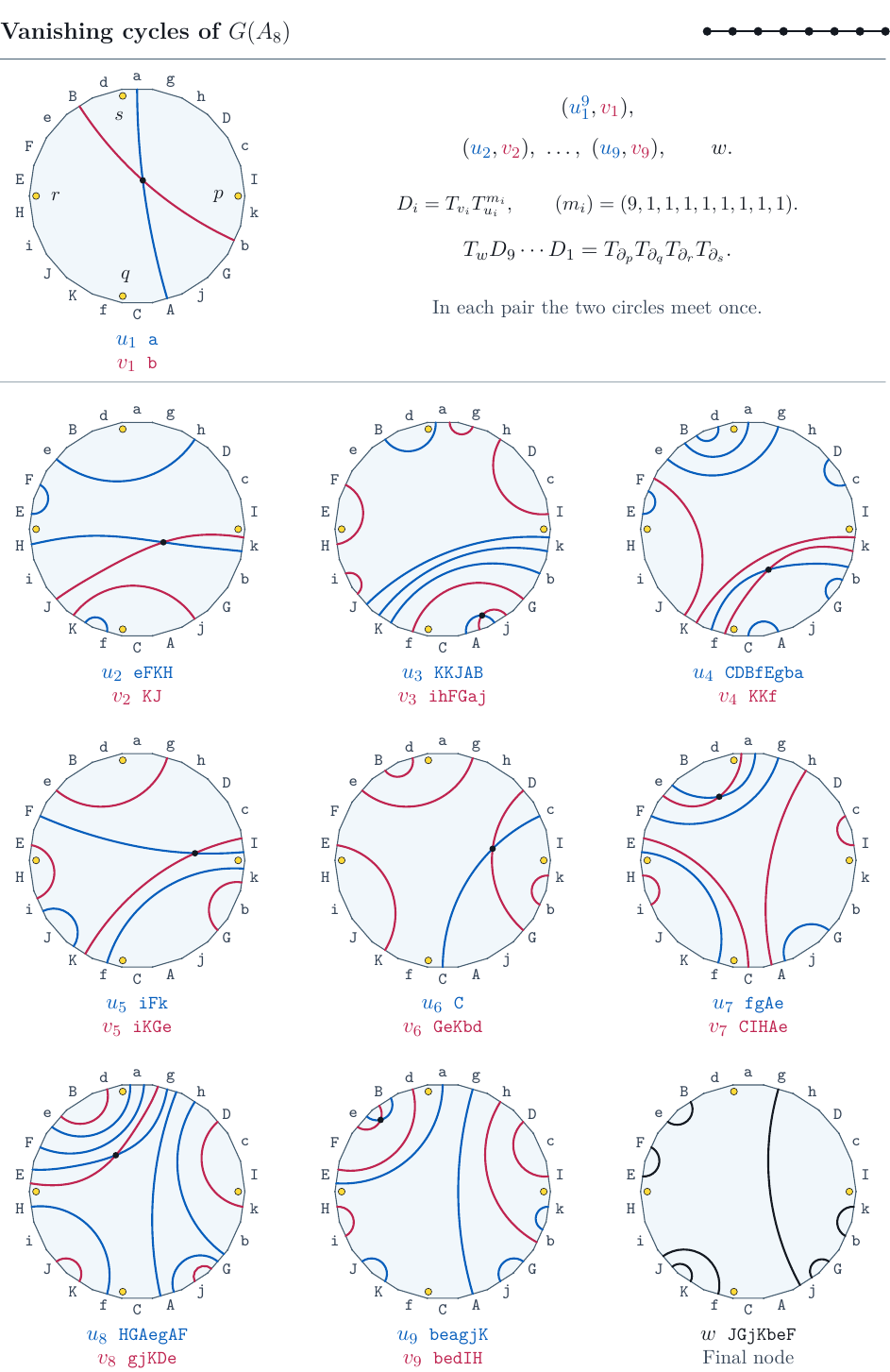}\label{fig:A8}
\end{center}
\clearpage

\begin{center}
\includegraphics[height=.963\textheight]{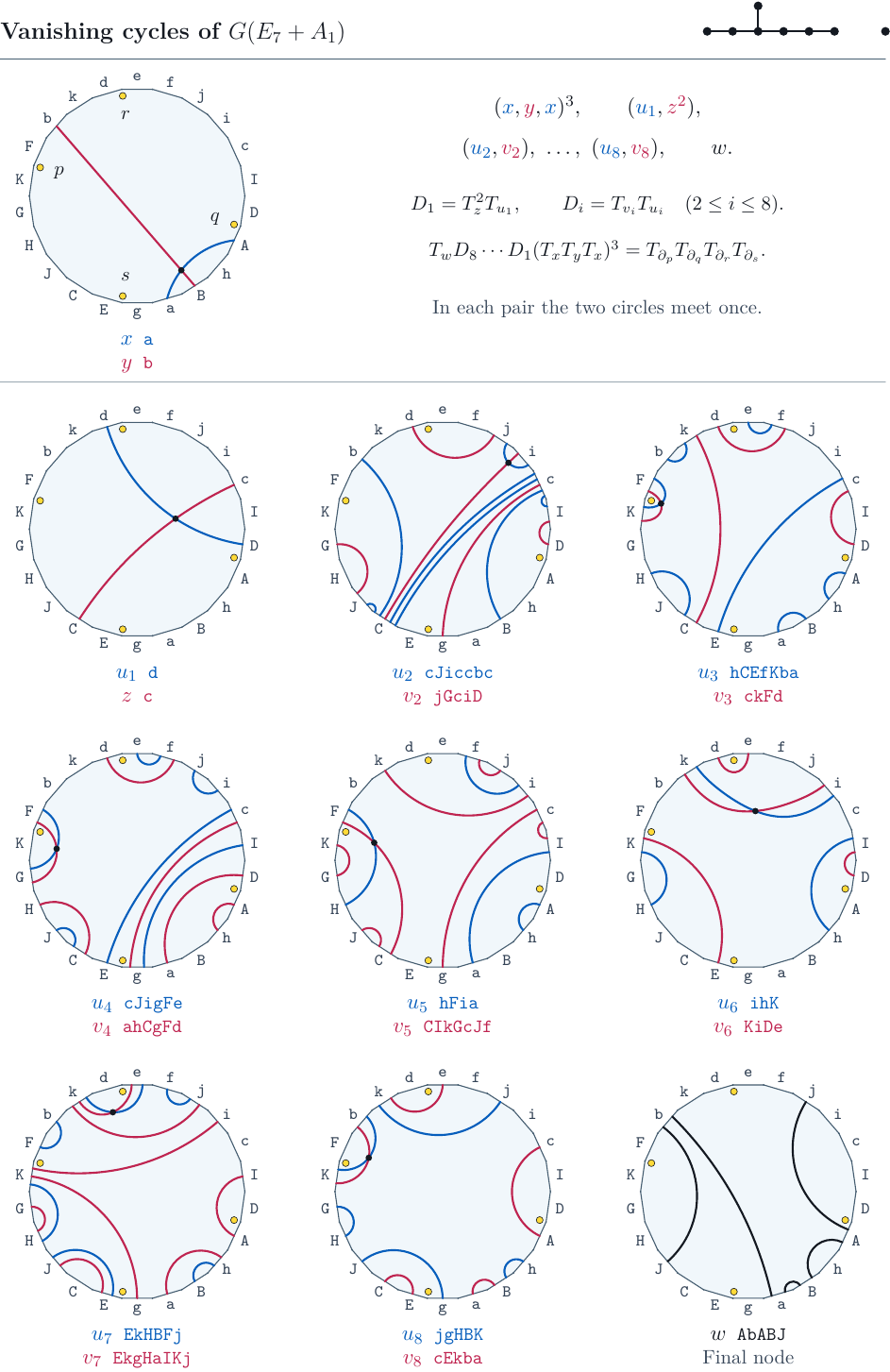}\label{fig:E7A1}
\end{center}
\clearpage

\begin{center}
\includegraphics[height=.963\textheight]{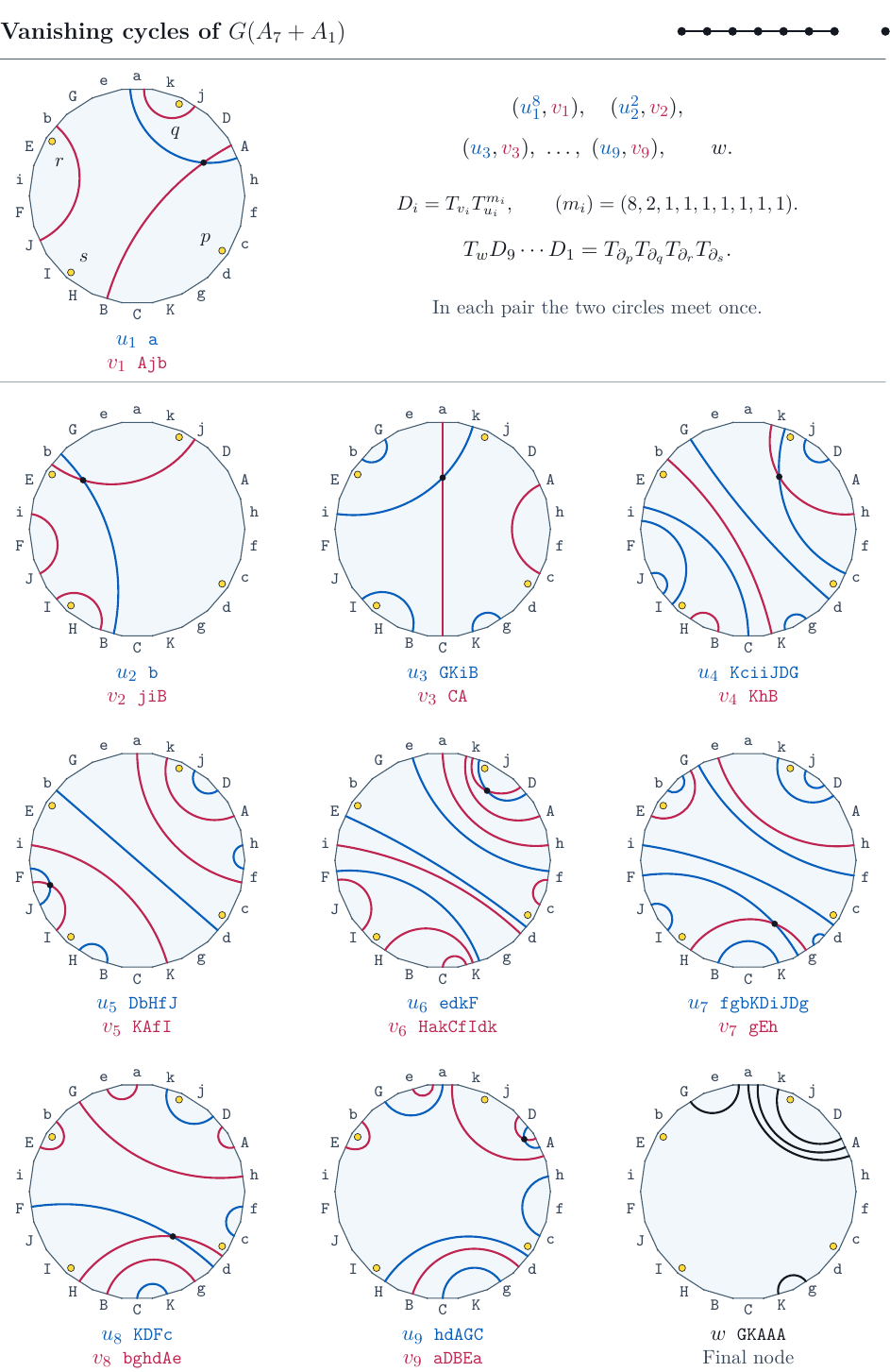}\label{fig:A7A1}
\end{center}
\clearpage

\begin{center}
\includegraphics[height=.963\textheight]{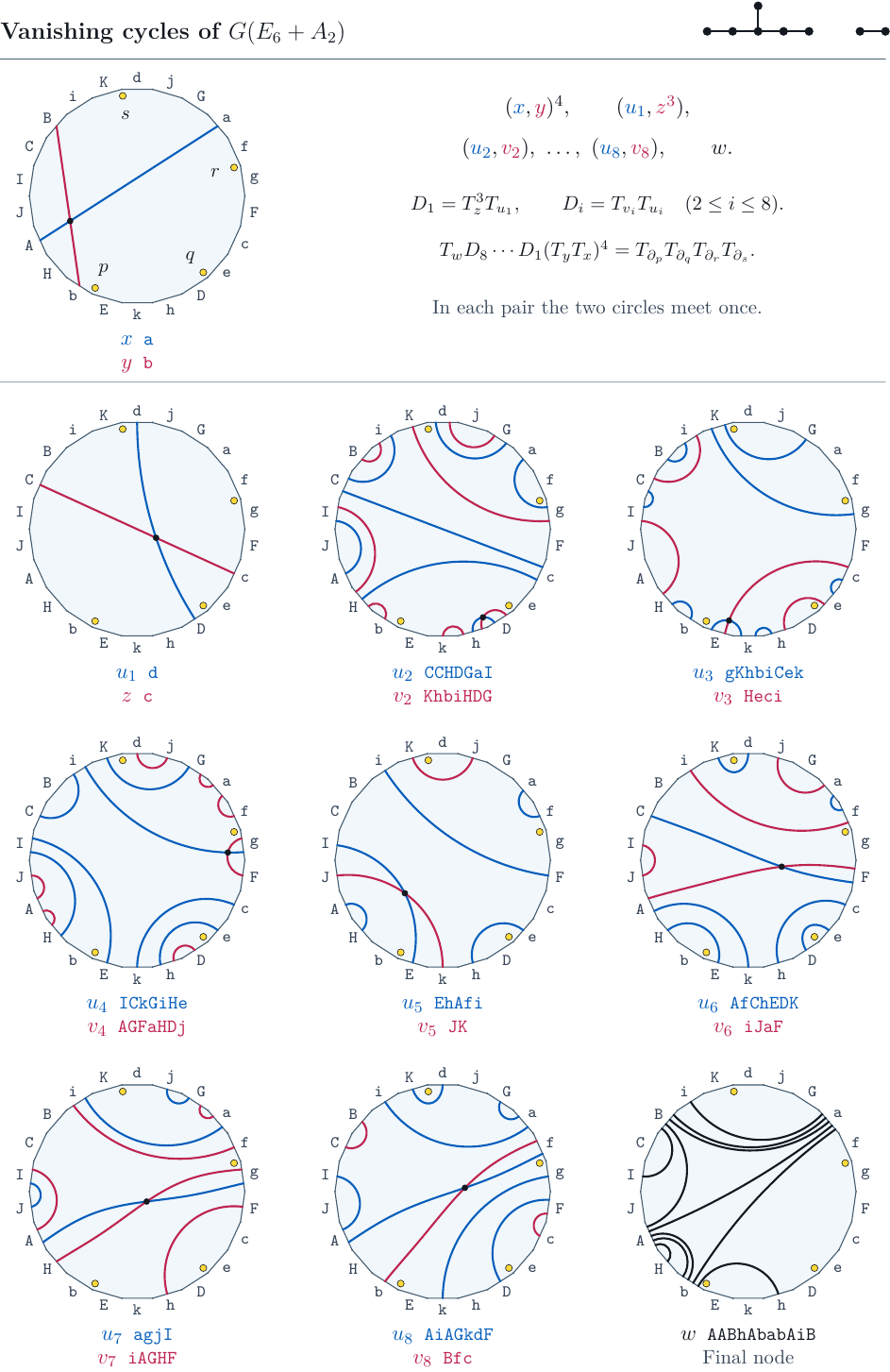}\label{fig:E6A2}
\end{center}
\clearpage

\begin{center}
\includegraphics[height=.963\textheight]{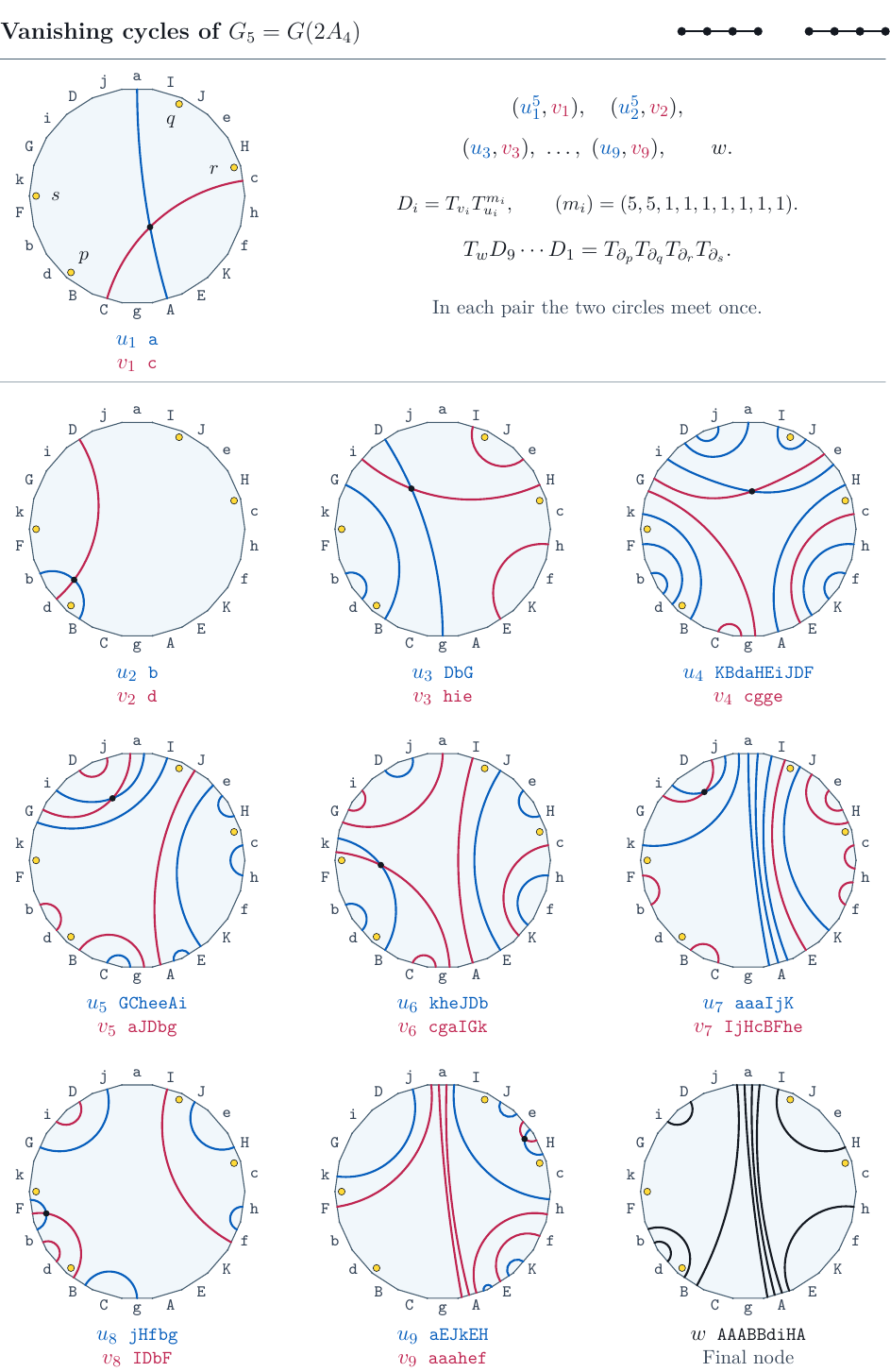}\label{pair:G5}
\end{center}
\clearpage

\begin{center}
\includegraphics[height=.963\textheight]{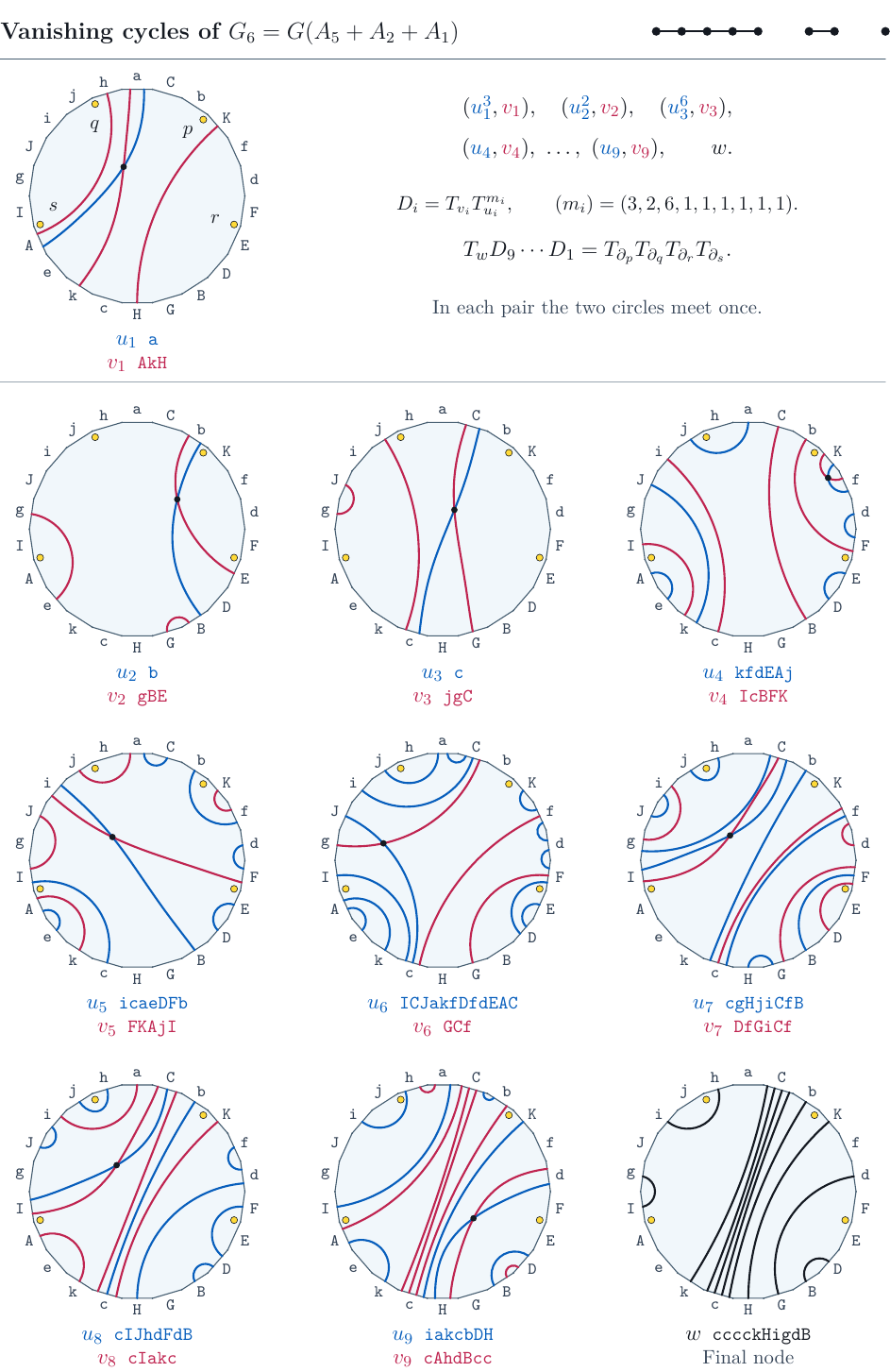}\label{pair:G6}
\end{center}
\clearpage

\begin{center}
\includegraphics[height=.963\textheight]{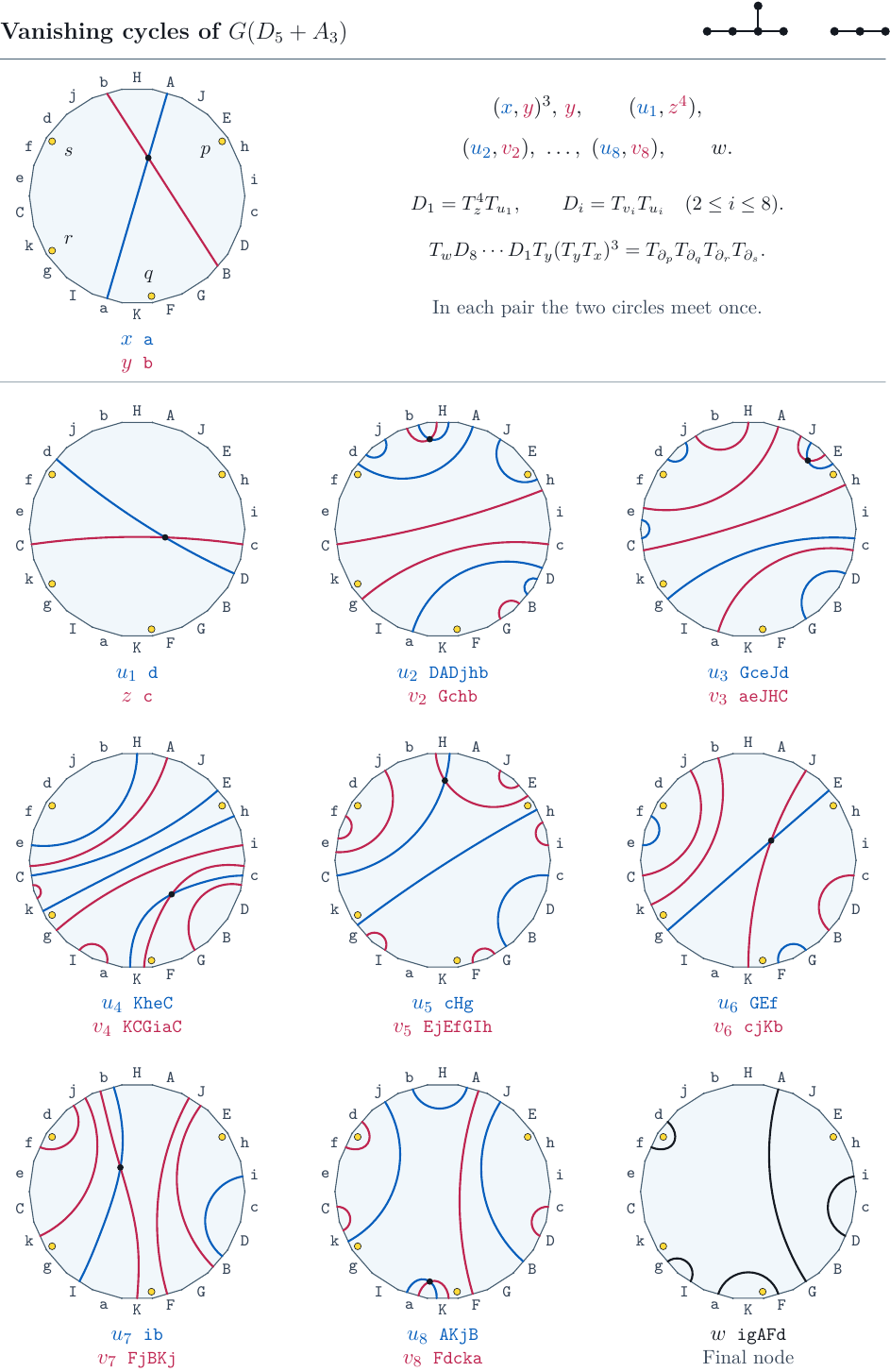}\label{fig:D5A3}
\end{center}
\clearpage

\begin{center}
\includegraphics[height=.963\textheight]{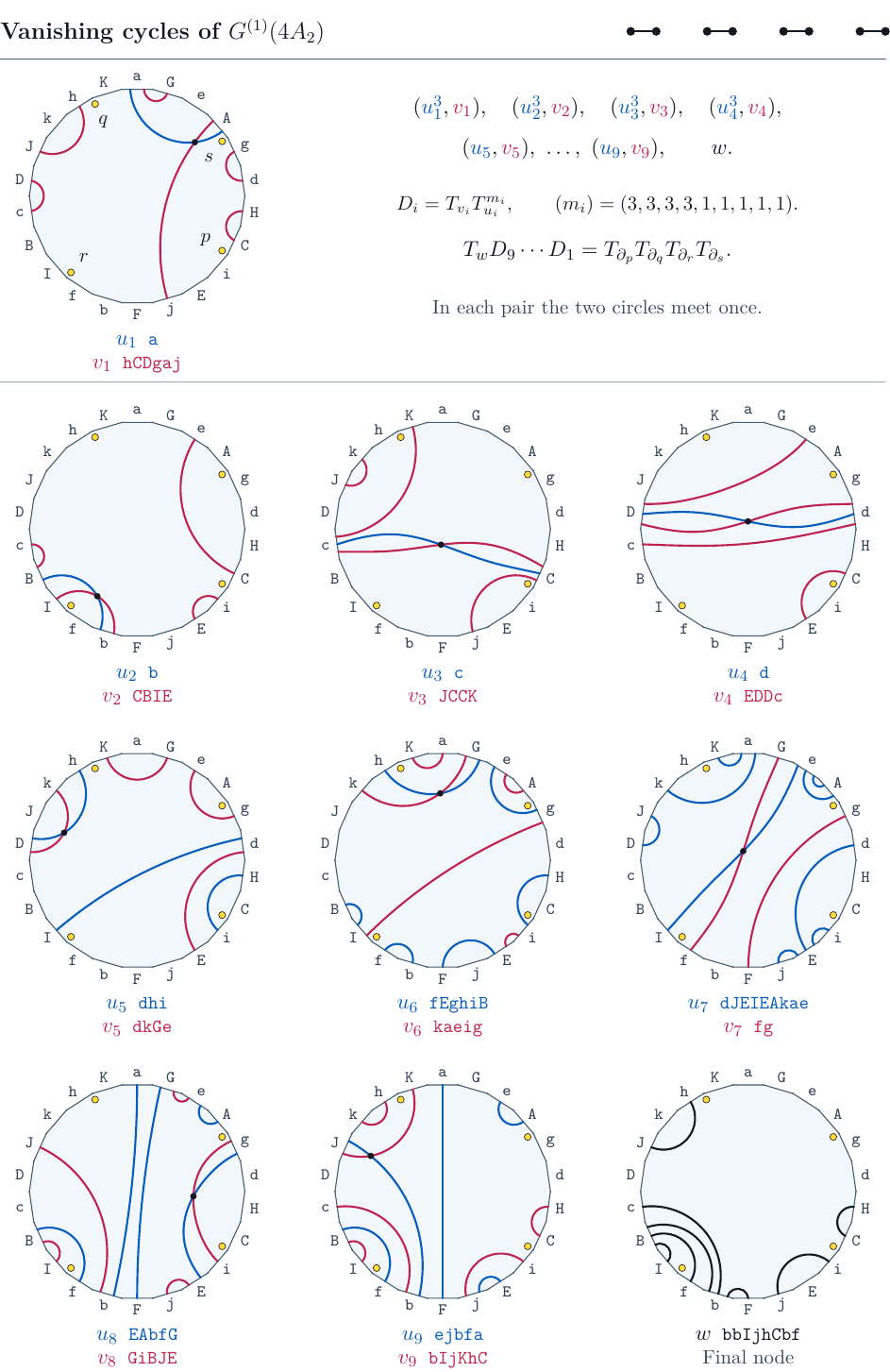}\label{fig:C18}
\end{center}
\clearpage

\begin{center}
\includegraphics[height=.963\textheight]{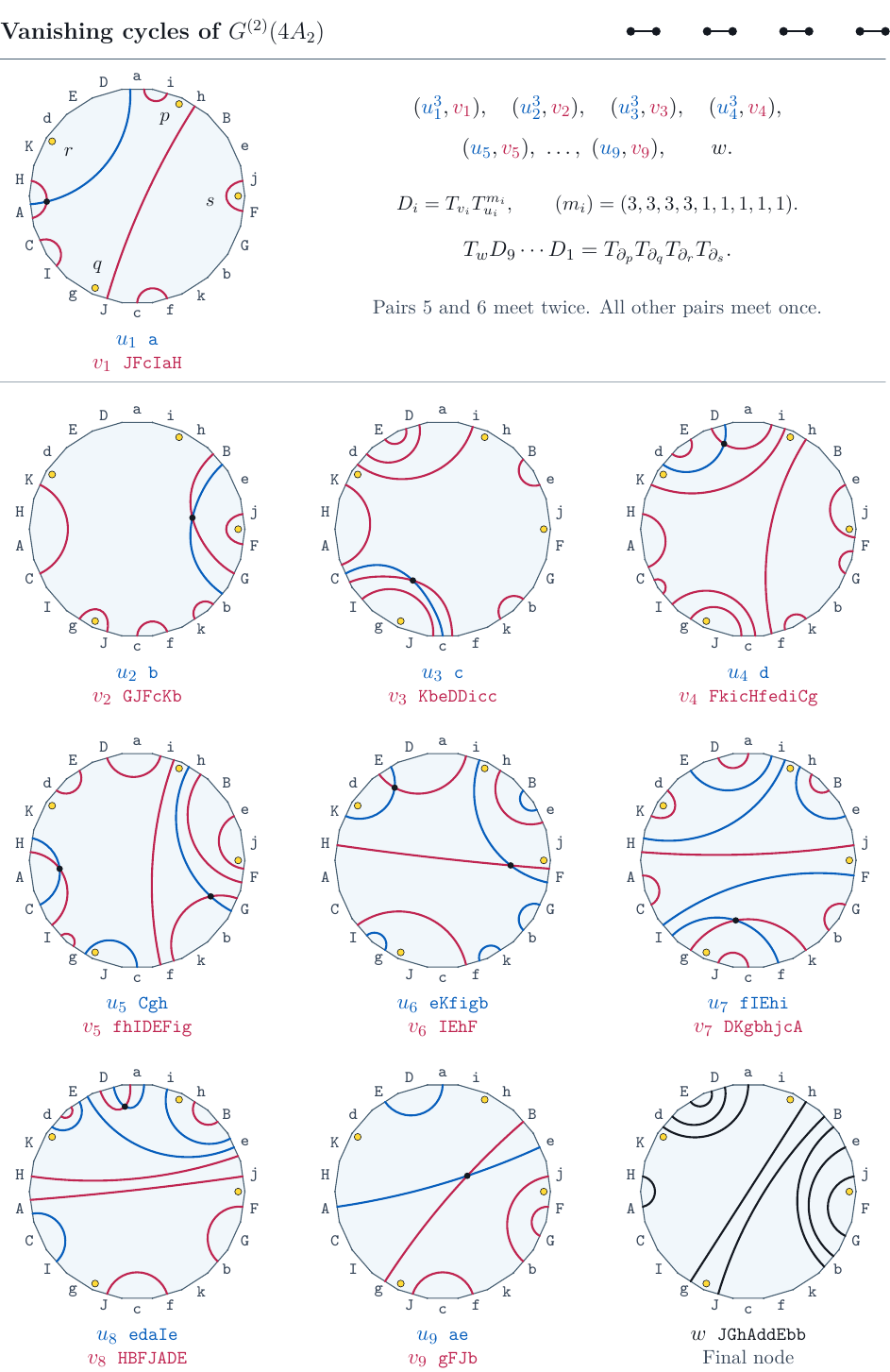}\label{fig:C2}
\end{center}
\clearpage

\begin{center}
\includegraphics[height=.963\textheight]{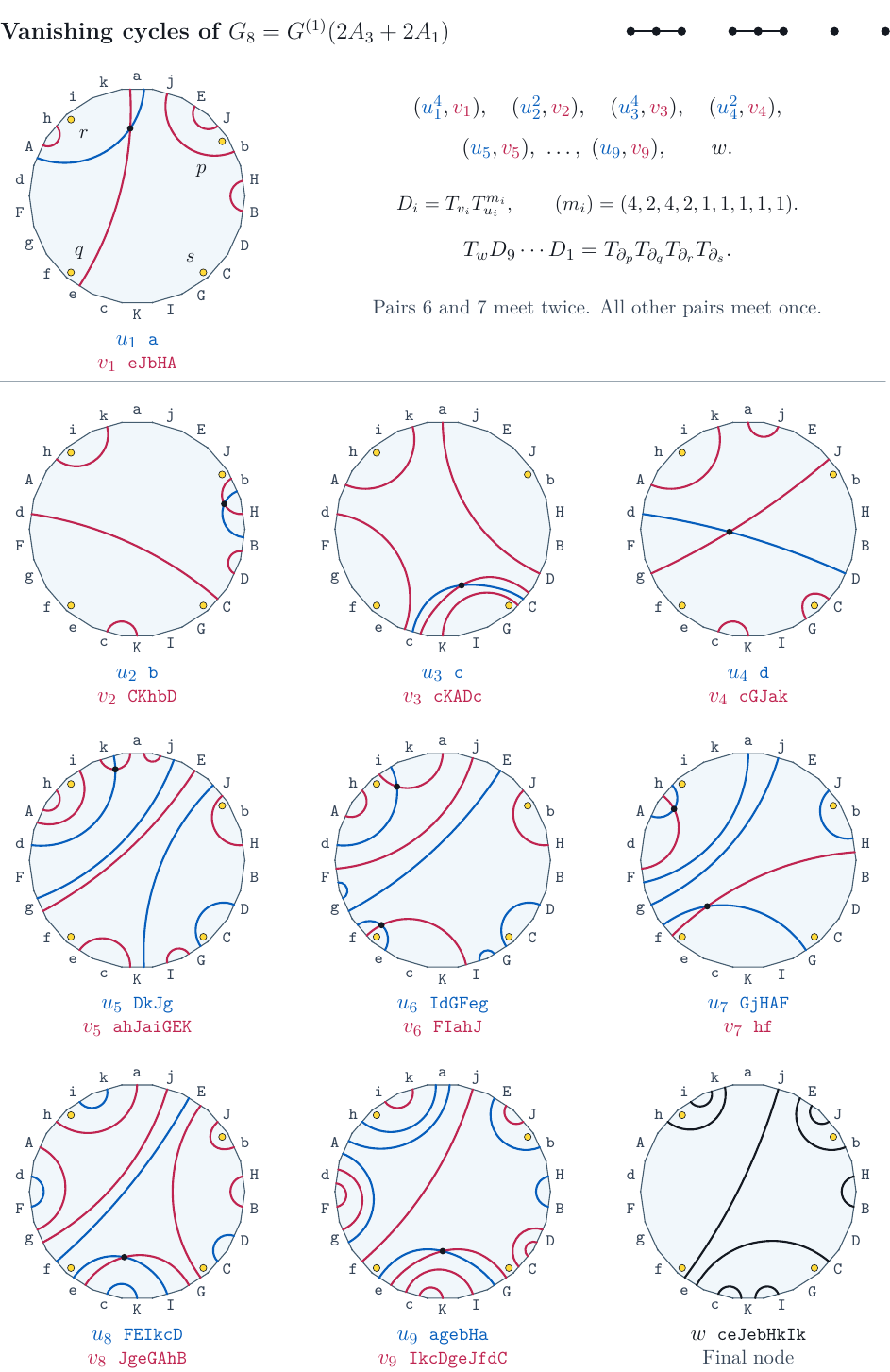}\label{pair:G8}
\end{center}
\clearpage

\begin{center}
\includegraphics[height=.963\textheight]{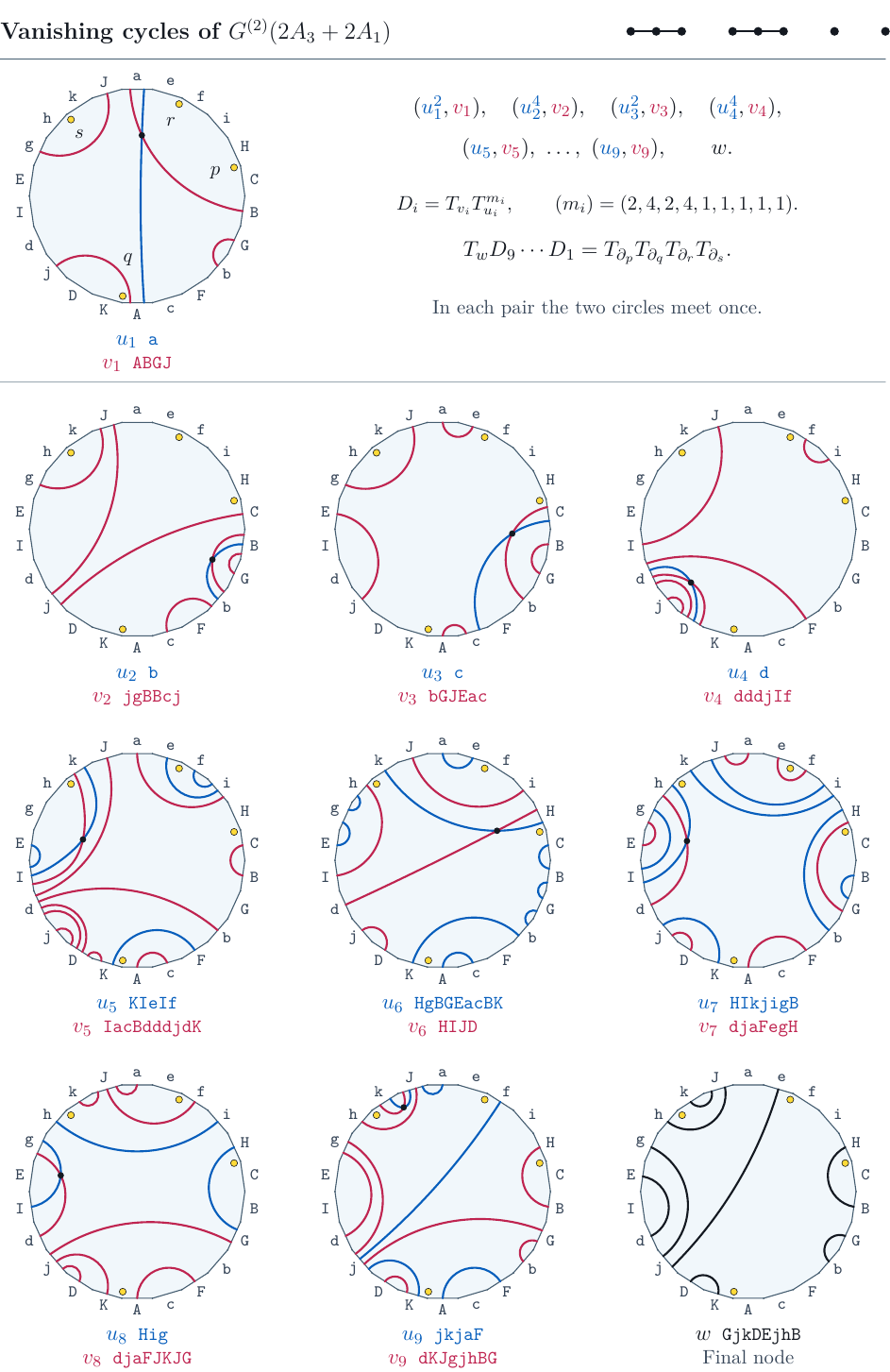}\label{fig:J01}
\end{center}
\clearpage

\begin{center}
\includegraphics[height=.963\textheight]{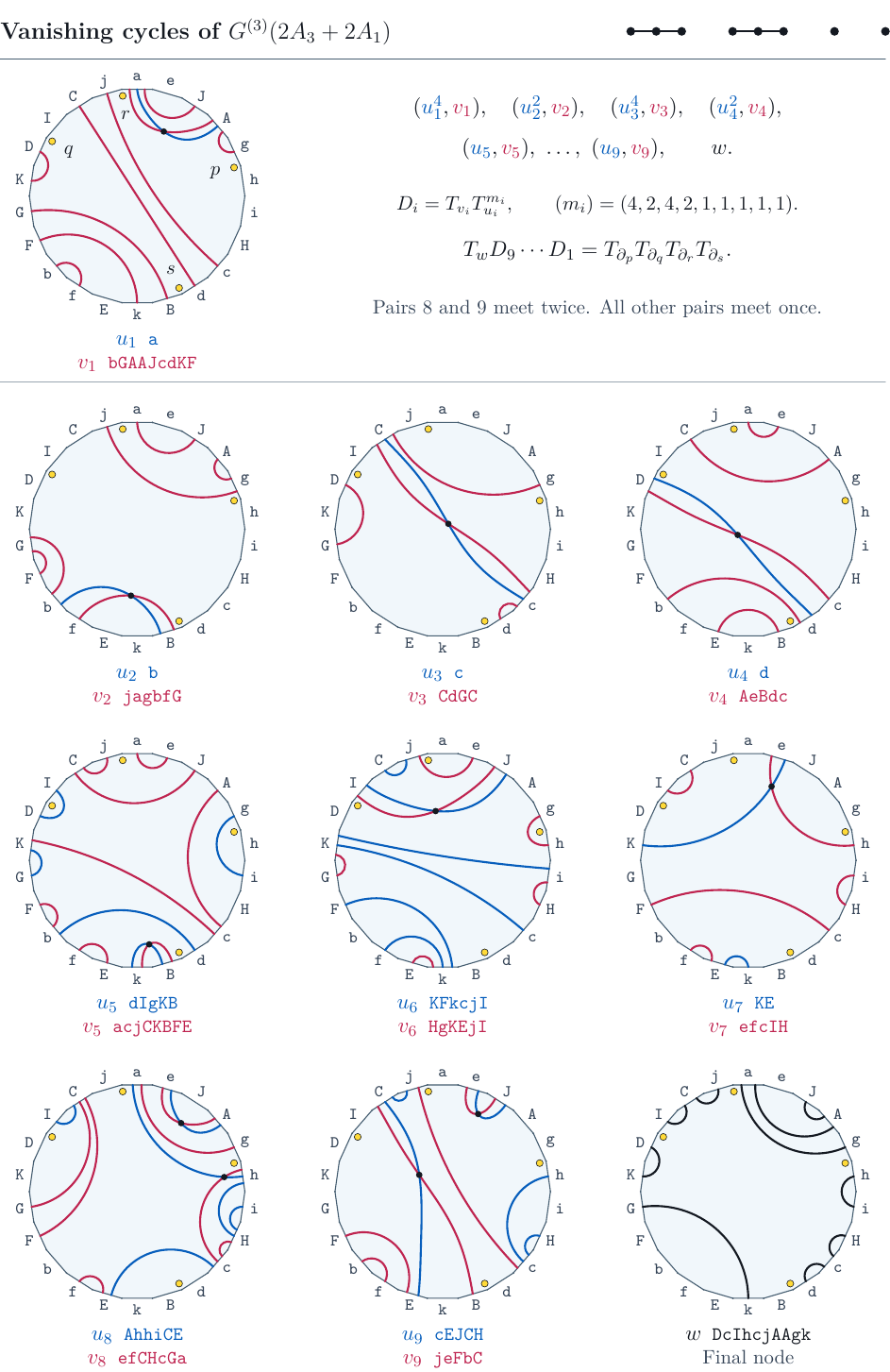}\label{fig:J03}
\end{center}
\clearpage

\begin{center}
\includegraphics[height=.963\textheight]{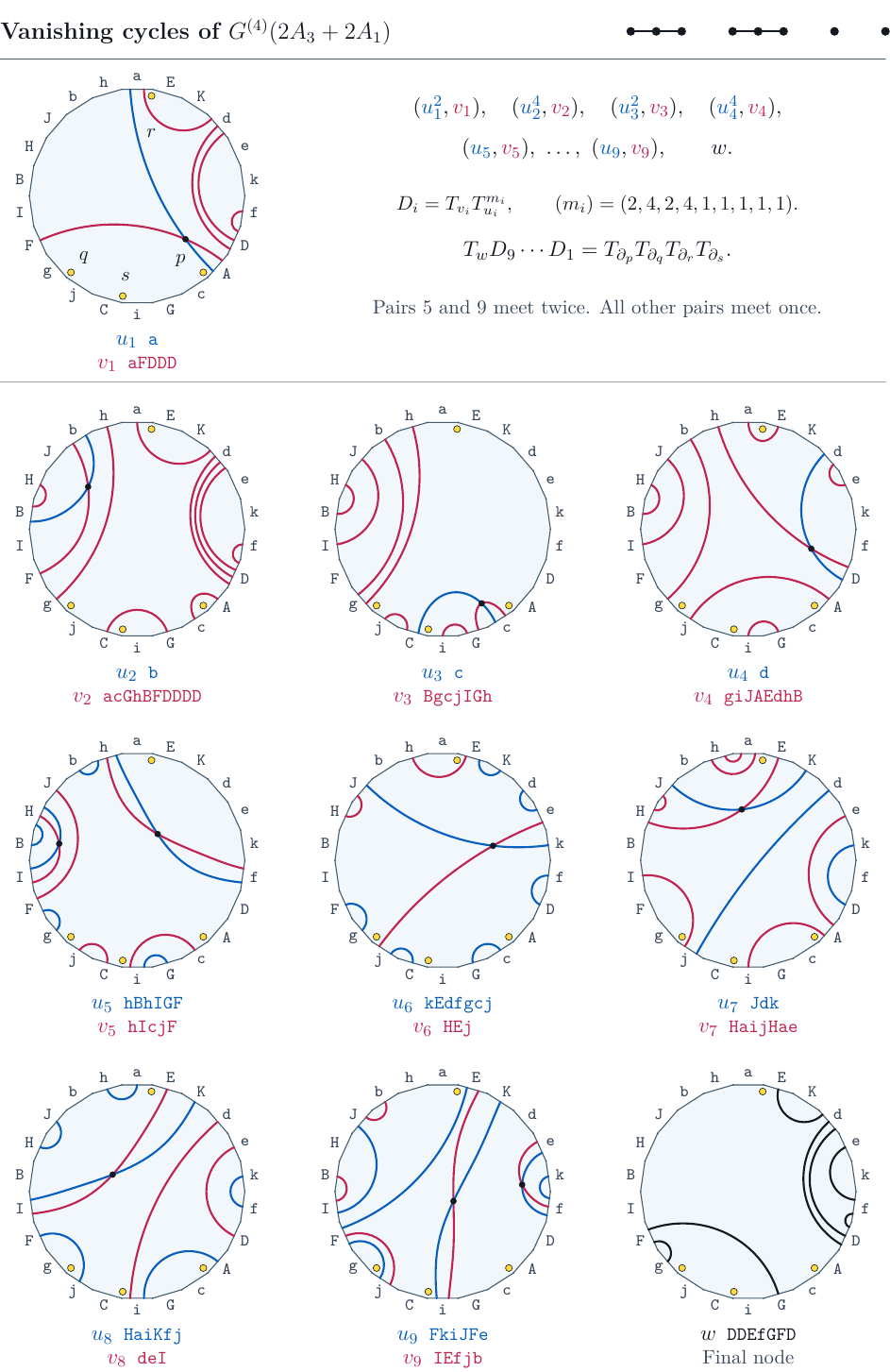}\label{fig:Q0}
\end{center}
\clearpage

\begin{center}
\includegraphics[height=.963\textheight]{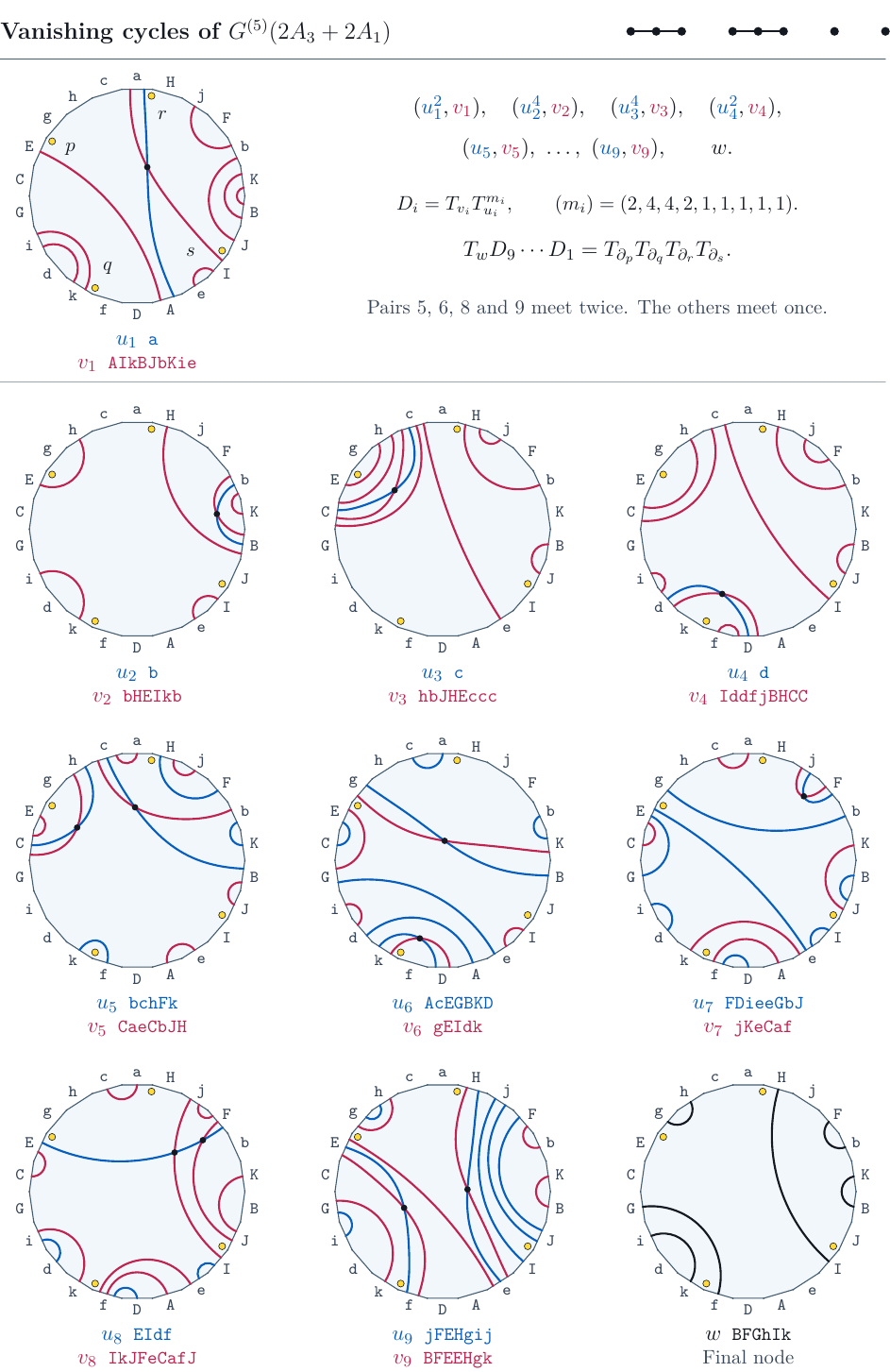}\label{fig:Q1}
\end{center}
\clearpage

\begin{center}
\includegraphics[height=.963\textheight]{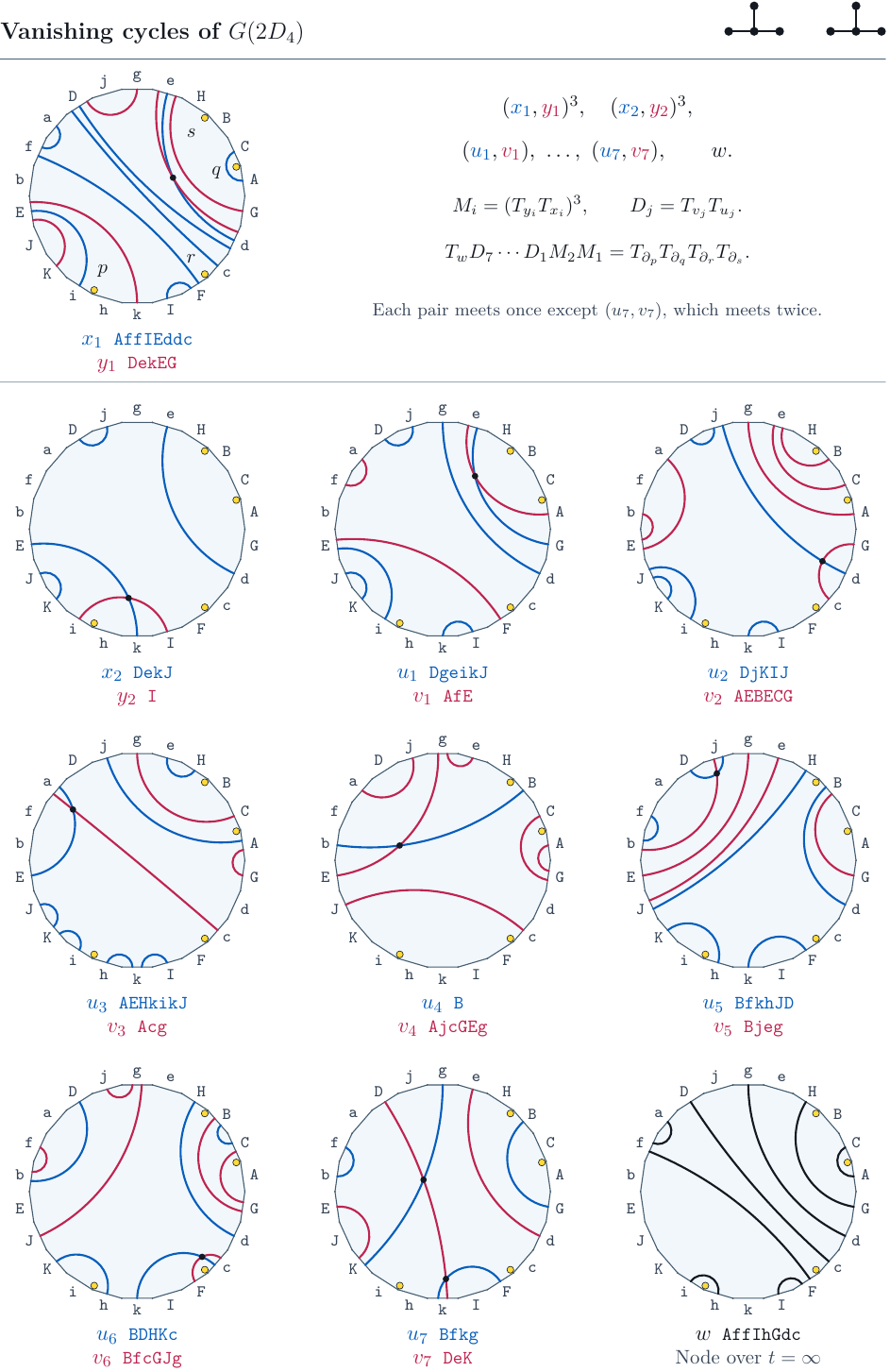}\label{fig:2D4}
\end{center}
\clearpage

\begin{center}
\includegraphics[height=.963\textheight]{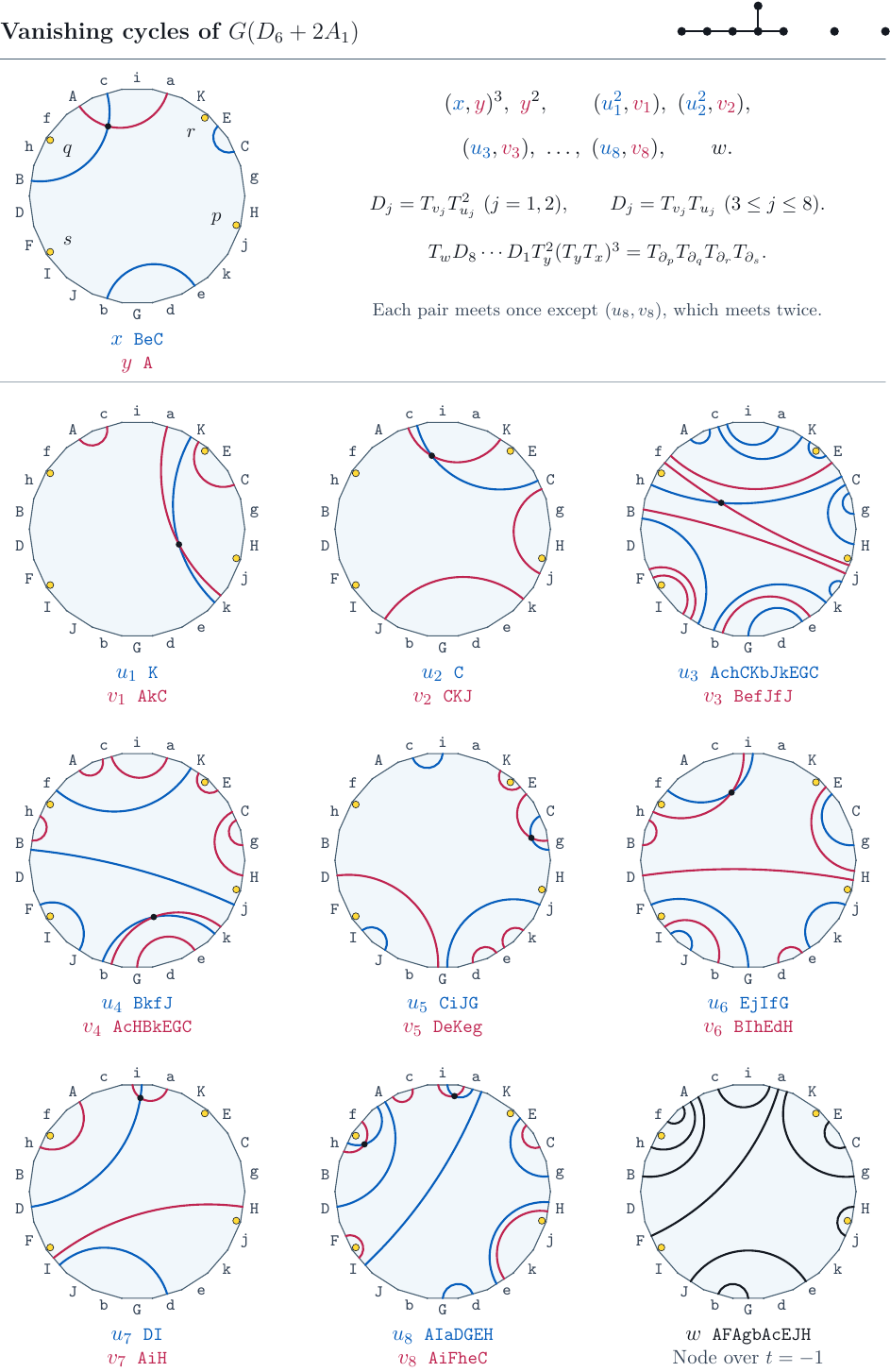}\label{fig:D62A1}
\end{center}
\clearpage

\section{Coefficients of the ADE pencils}\label{app:coeff}\label{par:first}
We use the parameters of Section~\ref{family} and
$t=x_1/x_0$. The values of $a_{12},a_{13},a_{23}$ at $(1,0)$ specify
the choice of line. The critical values locate the special fibers.
We round to six decimal places.

\begin{center}
\begin{tabular}{lcc}
\hline
Parameter & $G(E_8)$ (p.~\pageref{fig:E8}) & $G(D_8)$ (p.~\pageref{fig:D8})\\
\hline
$a$ & $\phantom{-}0.227760+0.023513\ii$ & $-0.436345-0.577344\ii$\\
$b$ & $-0.149510+1.571894\ii$ & $\phantom{-}0.891516+0.579671\ii$\\
$c$ & $-1.028648+2.309251\ii$ & $-0.660889-0.717001\ii$\\
$d$ & $-1.507631+1.155264\ii$ & $\phantom{-}1.006996-0.338870\ii$\\
$e$ & $-1.173665+0.060708\ii$ & $-0.433367+0.211191\ii$\\
$u$ & $-3.548159-1.896703\ii$ & $-1.725516-0.400637\ii$\\
$v$ & $\phantom{-}0.503946+0.520363\ii$ & $-0.257800+0.186755\ii$\\
$w$ & $\phantom{-}1.843610-0.532780\ii$ & $-0.241960-0.385815\ii$\\
$a_{12}(1,0)$ & $-0.589981-0.106906\ii$ & $\phantom{-}0.318823+0.805072\ii$\\
$a_{13}(1,0)$ & $\phantom{-}0.799876+0.342987\ii$ & $\phantom{-}0.057664+0.712393\ii$\\
$a_{23}(1,0)$ & $-1.578656+1.804162\ii$ & $\phantom{-}1.228209-1.650701\ii$\\
\hline
Critical value & $t_{*}\simeq -0.836898+0.689673\ii$ & $t_{*}\simeq -1.271358-0.559741\ii$\\
\hline
\end{tabular}
\end{center}

\begin{center}
\begin{tabular}{lcc}
\hline
Parameter & $G(A_8)$ (p.~\pageref{fig:A8}) & $G(E_7+A_1)$ (p.~\pageref{fig:E7A1})\\
\hline
$a$ & $\phantom{-}0.354821-0.022449\ii$ & $\phantom{-}0.195592+0.054212\ii$\\
$b$ & $\phantom{-}0.218826-0.783770\ii$ & $-1.009064-0.719520\ii$\\
$c$ & $-0.207639-0.696734\ii$ & $\phantom{-}0.114556-0.050949\ii$\\
$d$ & $\phantom{-}0.956289-0.134548\ii$ & $\phantom{-}0.822690+0.382297\ii$\\
$e$ & $\phantom{-}0.641192-0.180915\ii$ & $\phantom{-}0.413164+0.256797\ii$\\
$u$ & $\phantom{-}2.652692-3.318547\ii$ & $-0.672345-0.665862\ii$\\
$v$ & $-2.353378-1.177534\ii$ & $-0.008771+0.194920\ii$\\
$w$ & $-5.478014-1.956529\ii$ & $\phantom{-}0.598335+0.520019\ii$\\
$a_{12}(1,0)$ & $-0.366665-0.724975\ii$ & $\phantom{-}0.704838+0.748898\ii$\\
$a_{13}(1,0)$ & $\phantom{-}0.386800+0.380438\ii$ & $\phantom{-}0.882846+0.080168\ii$\\
$a_{23}(1,0)$ & $\phantom{-}0.214269-0.555404\ii$ & $-1.095109-0.541632\ii$\\
\hline
Critical values & $t_{*}\simeq -0.072414-0.177307\ii$ & $t_{E_7}\simeq -0.027212-1.243021\ii$\\
 & \textemdash & $t_{A_1}\simeq -0.358867+0.189961\ii$\\
\hline
\end{tabular}
\end{center}

\begin{center}
\begin{tabular}{lcc}
\hline
Parameter & $G(A_7+A_1)$ (p.~\pageref{fig:A7A1}) & $G(E_6+A_2)$ (p.~\pageref{fig:E6A2})\\
\hline
$a$ & $-0.320638+0.121723\ii$ & $\phantom{-}0.167602-0.029671\ii$\\
$b$ & $-0.405902-0.095250\ii$ & $\phantom{-}0.697814-0.963562\ii$\\
$c$ & $\phantom{-}0.974037-0.367081\ii$ & $\phantom{-}0.838434-0.660425\ii$\\
$d$ & $-0.536389-0.035718\ii$ & $-0.595615+0.465024\ii$\\
$e$ & $-0.243947-0.800902\ii$ & $-0.678709+0.327617\ii$\\
$u$ & $-2.276320-2.034926\ii$ & $\phantom{-}0.563818+0.483678\ii$\\
$v$ & $\phantom{-}3.793683+0.172632\ii$ & $\phantom{-}0.014574+0.064649\ii$\\
$w$ & $-2.102415-5.091059\ii$ & $\phantom{-}0.153624+0.839008\ii$\\
$a_{12}(1,0)$ & $\phantom{-}0.343655-0.029561\ii$ & $\phantom{-}1.396669+0.130842\ii$\\
$a_{13}(1,0)$ & $\phantom{-}0.684650+0.377770\ii$ & $\phantom{-}0.845311-0.218006\ii$\\
$a_{23}(1,0)$ & $-0.699024+0.209485\ii$ & $\phantom{-}1.069761-1.491893\ii$\\
\hline
Critical values & $t_{A_7}\simeq \phantom{-}0.216400+0.146986\ii$ & $t_{E_6}\simeq -0.270472+0.518645\ii$\\
 & $t_{A_1}\simeq -1.438386-0.174397\ii$ & $t_{A_2}\simeq -0.536748-0.156832\ii$\\
\hline
\end{tabular}
\end{center}

\clearpage
\subsection*{Coefficients for $2A_4$, $A_5+A_2+A_1$ and $D_5+A_3$}\label{par:three}
The first table gives the parameters of $G_5$ and $G_6$ from
Section~\ref{sec:G5}, together with the special critical values.
For $G_5$ the superscripts refer to $c_1,c_2$ on page~\pageref{fig:G5},
which correspond to $u_2,u_1$ on page~\pageref{pair:G5}, respectively.
For $G_6$ the cycles $u_1,u_2,u_3$ on page~\pageref{pair:G6} correspond
to the $A_2,A_1,A_5$ points in that order.
\begin{center}
\begin{tabular}{lcc}
\hline
Parameter & $G_5=G(2A_4)$ (p.~\pageref{pair:G5}) & $G_6=G(A_5+A_2+A_1)$ (p.~\pageref{pair:G6})\\
\hline
$a$ & $\phantom{-}0.062438-0.149098\ii$ & $\phantom{-}1.119998-0.606690\ii$\\
$b$ & $\phantom{-}0.558823-0.440322\ii$ & $\phantom{-}0.555208+0.069191\ii$\\
$c$ & $-0.485891-0.147045\ii$ & $\phantom{-}0.642003-0.239089\ii$\\
$d$ & $-1.534614-0.161555\ii$ & $\phantom{-}0.235761-0.185804\ii$\\
$e$ & $-0.155072+0.405756\ii$ & $\phantom{-}0.347508-0.212223\ii$\\
$u$ & $-1.052358-4.443109\ii$ & $\phantom{-}0.717530+0.002586\ii$\\
$v$ & $-4.227180+1.424388\ii$ & $-0.000665+0.002970\ii$\\
$w$ & $-5.842593-12.170302\ii$ & $\phantom{-}0.994316-1.262349\ii$\\
$a_{12}(1,0)$ & $\phantom{-}0.553181-0.640496\ii$ & $\phantom{-}30.861322+7.103220\ii$\\
$a_{13}(1,0)$ & $\phantom{-}0.719034-1.420756\ii$ & $-1.846420+0.958678\ii$\\
$a_{23}(1,0)$ & $\phantom{-}0.168181-1.489775\ii$ & $-1.325794+0.035628\ii$\\
\hline
Critical values & $t_{A_4}^{(1)}\simeq \phantom{-}1.665905+0.667754\ii$ & $t_{A_5}\simeq -0.468385-0.059964\ii$\\
 & $t_{A_4}^{(2)}\simeq -1.536731+1.205582\ii$ & $t_{A_2}\simeq -0.802822-0.127942\ii$\\
 & \textemdash & $t_{A_1}\simeq -0.191227-0.626788\ii$\\
\hline
\end{tabular}
\end{center}
Here and below the row labeled \emph{Vertices} lists the four marked
points in the order of the coordinate points for $y_0,y_1,y_2,y_3$.
\begin{center}
\begin{tabular}{lc}
\hline
Parameter & $G(D_5+A_3)$ (p.~\pageref{fig:D5A3})\\
\hline
$a$ & $\phantom{-}0.439232+0.751295\ii$\\
$b$ & $\phantom{-}0.580362+0.908989\ii$\\
$c$ & $-0.189992+1.318880\ii$\\
$d$ & $\phantom{-}0.689417-0.093101\ii$\\
$e$ & $\phantom{-}1.020574+0.078115\ii$\\
$u$ & $-0.462432+0.076728\ii$\\
$v$ & $-0.366574+0.022374\ii$\\
$w$ & $-0.489917+0.153350\ii$\\
$a_{12}(1,0)$ & $-1.402893+0.525536\ii$\\
$a_{13}(1,0)$ & $\phantom{-}0.485831+0.549008\ii$\\
$a_{23}(1,0)$ & $\phantom{-}0.392683+0.423267\ii$\\
\hline
$t_{D_5}$ & $\phantom{-}0.341414-1.122792\ii$\\
$t_{A_3}$ & $-1.006153-0.368399\ii$\\
\hline
Vertices & $(p,r,s,q)$\\
\hline
\end{tabular}
\end{center}

\clearpage
\subsection*{Coefficients for $4A_2$}\label{par:four}
The value $t_{u_j}$ corresponds to the blue circle $u_j$.
\begin{center}
\begin{tabular}{lcc}
\hline
Parameter & $G^{(1)}(4A_2)$ (p.~\pageref{fig:C18}) & $G^{(2)}(4A_2)$ (p.~\pageref{fig:C2})\\
\hline
$a$ & $\phantom{-}0.842603-0.262922\ii$ & $\phantom{-}1.045595-0.033956\ii$\\
$b$ & $\phantom{-}1.143242-0.383668\ii$ & $\phantom{-}0.551763+1.144339\ii$\\
$c$ & $\phantom{-}0.937349-0.370003\ii$ & $\phantom{-}1.917318+1.487091\ii$\\
$d$ & $\phantom{-}0.007788-1.129154\ii$ & $\phantom{-}0.206806-0.033470\ii$\\
$e$ & $\phantom{-}0.704128-1.076690\ii$ & $\phantom{-}0.072825-0.224995\ii$\\
$u$ & $-0.707744+0.926790\ii$ & $\phantom{-}1.761135+1.049147\ii$\\
$v$ & $-0.391825+0.029765\ii$ & $\phantom{-}0.143889-1.401379\ii$\\
$w$ & $\phantom{-}0.058949+1.855643\ii$ & $-0.235356+0.644606\ii$\\
$a_{12}(1,0)$ & $\phantom{-}1.614080-0.231275\ii$ & $-0.774710-0.860782\ii$\\
$a_{13}(1,0)$ & $\phantom{-}0.280597+0.523740\ii$ & $\phantom{-}1.011816+0.054079\ii$\\
$a_{23}(1,0)$ & $\phantom{-}0.198167+0.480885\ii$ & $\phantom{-}0.163483+0.437420\ii$\\
\hline
$t_{u_1}$ & $-0.831473+0.655970\ii$ & $-0.729746-1.659037\ii$\\
$t_{u_2}$ & $\phantom{-}0.031892+1.800232\ii$ & $-1.108543-0.375543\ii$\\
$t_{u_3}$ & $-0.693603-0.025711\ii$ & $-1.049558-0.853048\ii$\\
$t_{u_4}$ & $-1.154342-0.178633\ii$ & $-0.524193-1.684768\ii$\\
\hline
Vertices & $(r,q,p,s)$ & $(q,p,r,s)$\\
\hline
\end{tabular}
\end{center}

\clearpage
\subsection*{Coefficients for $G^{(i)}(2A_3+2A_1)$, $2\le i\le5$}\label{par:finite}
The critical values $t_{u_1},\ldots,t_{u_4}$ follow the blue circles in the
first four panels of each drawing. The exponents give the orders of
the corresponding nodes.
\begin{center}
\begin{tabular}{lcc}
\hline
Parameter & $G^{(2)}(2A_3+2A_1)$ (p.~\pageref{fig:J01}) & $G^{(3)}(2A_3+2A_1)$ (p.~\pageref{fig:J03})\\
\hline
$a$ & $\phantom{-}0.294445+1.926414\ii$ & $\phantom{-}1.504375+0.882404\ii$\\
$b$ & $-1.335424-0.260569\ii$ & $-1.254426+0.277222\ii$\\
$c$ & $-0.397046-2.129204\ii$ & $-1.759458-1.282897\ii$\\
$d$ & $\phantom{-}0.082106-1.686782\ii$ & $\phantom{-}1.368339-0.238629\ii$\\
$e$ & $\phantom{-}2.054991-1.033034\ii$ & $\phantom{-}0.727453+0.038968\ii$\\
$u$ & $-1.460038-1.662674\ii$ & $\phantom{-}0.225203+0.202870\ii$\\
$v$ & $\phantom{-}0.128814+2.484471\ii$ & $-0.508013+0.997349\ii$\\
$w$ & $-1.812914+0.687100\ii$ & $\phantom{-}0.069553+0.244562\ii$\\
$a_{12}(1,0)$ & $-0.624809-0.734334\ii$ & $\phantom{-}1.558442+1.163810\ii$\\
$a_{13}(1,0)$ & $-0.416774+0.281598\ii$ & $-0.208909-0.058657\ii$\\
$a_{23}(1,0)$ & $\phantom{-}0.018074-0.918727\ii$ & $\phantom{-}0.368745-0.184274\ii$\\
\hline
$t_{u_1}$ & $-0.027858-0.345470\ii$ & $-1.972550+0.504930\ii$\\
$t_{u_2}$ & $\phantom{-}0.377527+0.214378\ii$ & $-0.911033+0.162670\ii$\\
$t_{u_3}$ & $\phantom{-}0.236839-0.384287\ii$ & $-1.087328-0.147241\ii$\\
$t_{u_4}$ & $\phantom{-}0.351777-0.754682\ii$ & $-1.405039-0.285887\ii$\\
\hline
Vertices & $(s,q,r,p)$ & $(s,p,q,r)$\\
\hline
\end{tabular}
\end{center}

\begin{center}
\begin{tabular}{lcc}
\hline
Parameter & $G^{(4)}(2A_3+2A_1)$ (p.~\pageref{fig:Q0}) & $G^{(5)}(2A_3+2A_1)$ (p.~\pageref{fig:Q1})\\
\hline
$a$ & $\phantom{-}0.010154+0.256175\ii$ & $\phantom{-}0.052932+0.679604\ii$\\
$b$ & $\phantom{-}0.269924+0.356182\ii$ & $-1.261853+0.035531\ii$\\
$c$ & $-0.254612+0.306277\ii$ & $\phantom{-}0.109359-0.672106\ii$\\
$d$ & $-0.226950-0.070043\ii$ & $-0.651571-0.344537\ii$\\
$e$ & $-0.332387-0.151899\ii$ & $-0.344458+0.156562\ii$\\
$u$ & $-0.089404-0.379710\ii$ & $-1.212660+2.114975\ii$\\
$v$ & $-0.001469+0.045046\ii$ & $-0.624523+0.090105\ii$\\
$w$ & $\phantom{-}0.382664-0.171780\ii$ & $\phantom{-}1.827152-0.736318\ii$\\
$a_{12}(1,0)$ & $\phantom{-}0.589060+0.021625\ii$ & $-1.266564-2.137283\ii$\\
$a_{13}(1,0)$ & $\phantom{-}0.988230+0.172042\ii$ & $\phantom{-}0.411474+0.150860\ii$\\
$a_{23}(1,0)$ & $\phantom{-}1.348995-0.648021\ii$ & $-0.326251-0.677089\ii$\\
\hline
$t_{u_1}$ & $-1.549465+0.878493\ii$ & $-0.989626+0.269154\ii$\\
$t_{u_2}$ & $-1.454766-0.095258\ii$ & $-1.420358+0.465490\ii$\\
$t_{u_3}$ & $-1.107182-0.019035\ii$ & $-1.011854+0.271207\ii$\\
$t_{u_4}$ & $-2.568426+0.160399\ii$ & $-1.155408+0.833145\ii$\\
\hline
Vertices & $(r,s,p,q)$ & $(p,r,q,s)$\\
\hline
\end{tabular}
\end{center}

\end{document}